\documentclass[11pt]{amsart}
\usepackage[utf8]{inputenc}
\usepackage[T1]{fontenc}
\usepackage{amsmath,amssymb,amsthm}
\usepackage[colorlinks=true,linkcolor=blue,citecolor=blue]{hyperref}
\usepackage[margin=3cm]{geometry}
\usepackage{soul}
\usepackage{comment}
\usepackage{orcidlink}

\newcommand{\Nat}{{\mathbb{N}}}
\newcommand{\Z}{\mathbb{Z}}

\newcommand{\lowdens}{\underline{\operatorname{d}}}

\newtheorem{thm}{Theorem}[section]
\newtheorem{lem}[thm]{Lemma}
\newtheorem{pro}[thm]{Proposition}
\newtheorem{cor}[thm]{Corollary}
\newtheorem{fact}[thm]{Fact}
\newtheorem{que}[thm]{Question}
\theoremstyle{definition}
\newtheorem{defi}[thm]{Definition}
\theoremstyle{remark}
\newtheorem{rem}[thm]{Remark}

\usepackage{todonotes}

\usepackage{tikz}
\usetikzlibrary{decorations.pathreplacing}

\newcommand{\N}{{\mathbb{N}}}

\newcommand{\Real}{{\mathbb{R}}}

\newcommand{\alf}{A}
\newcommand{\binalf}{\{0,1\}}
\newcommand{\FS}{\alf^\Nat}
\newcommand{\binFS}{\binalf^\Nat}

\newcommand{\dbar}{\bar{d}}

\newcommand{\fbar}{\bar{f}} 
\newcommand{\fw}{\fbar} 
\newcommand{\fcpl}{\fbar} 
\newcommand{\fjoin}{\fbar_{\Jng}} 
\newcommand{\Dom}{\operatorname{Dom}}
\newcommand{\Rng}{\operatorname{Rng}}

\newcommand{\abs}[1]{\left| #1 \right|}
\newcommand{\Set}[1]{\left\{ #1 \right\}}
\newcommand{\Floor}[1]{{\left\lfloor #1 \right\rfloor}}

\newcommand{\oddo}[2]{\scalebox{0.5}{$[#1..#2)$}}

\newcommand{\Coup}{\mathcal{C}}
\newcommand{\Jng}{\mathcal{J}}
\newcommand{\eps}{\varepsilon}
\newcommand{\occ}{\operatorname{occ}}

\newcommand{\dTV}{d_{\mathrm{TV}}}
\newcommand{\one}{\mathbf 1}
\newcommand{\bs}{\mathcal B}
\DeclareMathOperator{\osc}{osc}
\DeclareMathOperator{\Lip}{Lip}

\newcommand{\spr}{\Delta}

\makeatletter
\newcommand{\labelrel}[2]{\mathrel{%
  \overset{\makebox[0pt]{\mbox{\normalfont
    \scriptsize\ifmeasuring@\else\refstepcounter{equation}\ltx@label{#2}\fi
    (\theequation)}}}{#1}}}
\makeatother

\author{Dawid\ Bucki \orcidlink{0009-0003-2583-3009} \and Michal\ Kupsa \orcidlink{0000-0002-8507-5882} \and Dominik\ Kwietniak \orcidlink{0000-0002-7794-2835}}

\address[D.\ Bucki]{Faculty of Mathematics and Computer Science, Jagiellonian University in Krakow, ul. \L o\-jasiewicza 6, 30-348 Krak\'ow, Poland\newline Doctoral School of Exact and Natural Sciences, Jagiellonian University in Krakow,  ul. \L o\-jasiewicza 11, 30-348, Krak\'ow, Poland}\email{dawid.bucki@doctoral.uj.edu.pl}
\urladdr{www.im.uj.edu.pl}

\address[M.\ Kupsa]{ The Czech Academy of Sciences, Institute of Information Theory and Automation, Prague 8, CZ-18208}\email{kupsa@utia.cas.cz}
\urladdr{michalkupsa.zentropik.cz}

\address[D.\ Kwietniak]{Faculty of Mathematics and Computer Science, Jagiellonian University in Krakow, ul. \L o\-jasiewicza 6, 30-348 Krak\'ow, Poland}\email{dominik.kwietniak@uj.edu.pl}
\urladdr{www.im.uj.edu.pl/DominikKwietniak/}

\title{On (non-) equivalence of variants of $\fbar$-distance for invariant measures}

\date{\today}

\begin{document}

\begin{abstract}
There are two natural ways to extend the normalised edit distance
from finite words to finite-state stationary processes: one, denoted $\fcpl$, minimises
over arbitrary couplings, and the other, denoted $\fjoin$, over stationary couplings
(joinings). A remark by Ornstein, Rudolph, and Weiss asserts that the
resulting $\fbar$-distances are equivalent on ergodic processes. We
show that this is false. We construct ergodic shift-invariant measures $\mu_0,\mu_1,\ldots$  on  a one-sided full shift over a finite alphabet 
such that
\[
  \fcpl(\mu_m,\mu_0)\longrightarrow 0,
  \qquad
  \fjoin(\mu_m,\mu_0)\geq \frac38
\]
for every $m\geq1$. Thus, the coupling-based topology induced by $\fcpl$ is strictly
weaker than the joining-based topology induced by $\fjoin$, even on ergodic measures.
We also compare six natural variants of each definition: the six
coupling-based variants are uniformly equivalent, whereas the six
joining-based variants are equal. 
Finally, all coupling and joining variants coincide whenever one
of the two shift-invariant measures is loosely Kronecker.

\end{abstract}


\maketitle

\section{Introduction}

\subsection{Coupling and joining versions of the \texorpdfstring{$\fbar$}{fbar}-distance}
\label{subsec:intro-two-recipes}

Let $\alf$ be a finite alphabet and let $\FS$ be the one-sided full shift over $\alf$.

For words $u,v\in\alf^n$ of equal length, write $\operatorname{LCS}(u,v)$ for the length of their longest common subsequence and set
\[
  \fw(u,v)=\frac{n-\operatorname{LCS}(u,v)}{n}.
\]
This is the normalised edit distance: $\fw(u,v)$ is the smallest proportion of symbols that must be deleted from each word to obtain the same remaining word.

For $x,y\in\FS$ and $n\geq 1$, we compare their initial $n$-blocks by
\[
  \fw_n(x,y)=\fw\bigl(x_{[0,n)},y_{[0,n)}\bigr).
\]
For $x,y\in\FS$, set
\[
  \fbar(x,y):=\limsup_{n\to\infty}\fw_n(x,y).
\]

In Section~\ref{sec:defs}, we recall the definition for words of different lengths.

A shift-invariant Borel probability measure on $\FS$ is the law of a stationary process with values in $\alf$. There are two natural ways to extend the edit distance to such measures.

Let $\Coup(\mu,\nu)$ be the set of couplings of two Borel probability measures $\mu$ and $\nu$ on $\FS$. The usual $\fbar$-distance is
\begin{equation}\label{eq:intro-fcpl}
  \fcpl(\mu,\nu)
  = \limsup_{n\to\infty}\inf_{\xi\in\Coup(\mu,\nu)} \int \fw_n\,d\xi.
\end{equation}
For fixed $n$, the cost $\int\fw_n\,d\xi$ depends only on the $n$-block marginals of $\mu$ and $\nu$, and the infimum is attained; see Lemma~\ref{lem:coupling-extension}. Thus~\eqref{eq:intro-fcpl} is the limit superior of the optimal values of a sequence of finite optimal transport problems.

The second definition restricts the admissible transport plans (couplings) to joinings.

For shift-invariant $\mu$ and $\nu$, let $\Jng(\mu,\nu)$ denote the set of $(\sigma\times\sigma)$-invariant couplings of $\mu$ and $\nu$, and put
\begin{equation}\label{eq:intro-fjoin}
  \fjoin(\mu,\nu)
  = \limsup_{n\to\infty}\inf_{\lambda\in\Jng(\mu,\nu)} \int \fw_n\,d\lambda
  = \inf_{\lambda\in\Jng(\mu,\nu)}\int \fbar\,d\lambda.
\end{equation}
Theorem~\ref{thm:joining-equality} proves the second equality.

Both $\fcpl$ and $\fjoin$ are metrics on the shift-invariant measures, and both refine the weak$^*$ topology; see Proposition~\ref{pro:frequency-bound}. Since every joining is a coupling, we have
\begin{equation}\label{ineq:fcpl-le-fjoin}
  \fcpl(\mu,\nu)\leq \fjoin(\mu,\nu)
  \qquad \text{for all shift-invariant measures $\mu,\nu$ on $\FS$.}
\end{equation}

The two analogous definitions of Ornstein's $\dbar$-distance coincide. Indeed, one defines $\dbar$ by replacing $\fw_n$ in \eqref{eq:intro-fcpl} or in \eqref{eq:intro-fjoin} with the normalised Hamming distance
\begin{equation}\label{eq:dbar-n}
  \dbar_n(x,y)=\frac{1}{n}\#\{0\leq j<n:x_j\neq y_j\}.
\end{equation}
Note that $n\dbar_n$ is the orbit sum of the single-coordinate $\{0,1\}$-valued cost $\dbar_1$. After lifting a finite-block coupling to a coupling of the full processes, averaging it along the orbit preserves its Hamming cost and produces a joining in the limit. Hence, the joining-based version of $\dbar$ is the same as the coupling-based variant.

For the edit distance, $n\fw_n$ is subadditive but not additive, and $\fw_n$ is not an orbit average of a local cost. Thus, there is no direct analogue of this argument for $\fbar$.

\subsection{The remark of Ornstein, Rudolph and Weiss and the main result}
\label{subsec:intro-orw-remark}

This paper began with an attempt to justify a remark at the end of Section~2 of the memoir of Ornstein, Rudolph, and Weiss~\cite[pp.~12--13]{Ornstein82equivalence}. 
The memoir defines the $\fbar$-distance between ergodic processes in a form equivalent to~\eqref{eq:intro-fcpl}. The remark asserts, up to the passage between one- and two-sided processes, that two ergodic processes are close in this distance if and only if they admit an ergodic joining $\lambda$ for which $\int\fbar\,d\lambda$ is small. In the notation above, it asserts that the metrics $\fcpl$ and $\fjoin$ are equivalent on ergodic measures on $\FS$. The two metrics are clearly comparable by~\eqref{ineq:fcpl-le-fjoin}, but we found neither a proof nor a counterexample for their equivalence in the literature. We settle this question by constructing a counterexample. Although we formulate the construction for one-sided shifts, the same argument applies to their two-sided counterparts.

Theorem~\ref{thm:main} produces a finite alphabet $\alf$, ergodic shift-invariant measures $\mu_0,\mu_1,\mu_2,\ldots$ on $\FS$, and a strictly increasing sequence of integers $(L(m))_{m\geq 1}$ such that, for every $m\geq 1$,
\[
  \fcpl(\mu_m,\mu_0)\leq \frac{2}{L(m)}
  \qquad\text{and}\qquad
  \fjoin(\mu_m,\mu_0)\geq \frac{3}{8}.
\]
Hence $\mu_m\to\mu_0$ in the coupling-based distance $\fcpl$ but not in the joining-based distance $\fjoin$. The two metrics induce different topologies even on ergodic measures, with the $\fcpl$-topology being strictly weaker (coarser); see Corollary~\ref{cor:topologies}.

To the best of our knowledge, the remark stating that $\fcpl$ and $\fjoin$ are equivalent is not used elsewhere in~\cite{Ornstein82equivalence}, so this correction does not affect the other results of the memoir.

The construction modifies the block system used by Feldman~\cite{feldman1976}. We build a hierarchical sequence $z\in\FS$, generic for an ergodic shift-invariant measure $\mu_0$. For $m\geq 1$, the sequence $z^{(m)}$ is obtained from $z$ by inserting one spacer after every $L(m)$ symbols, and it is generic for an ergodic shift-invariant measure $\mu_m$.

The order-preserving correspondence between the letters of $z$ and the non-spacer positions of $z^{(m)}$ has an edit distance cost of order $1/L(m)$. Averaging this correspondence gives a coupling of $\mu_0$ and $\mu_m$ realizing the transport cost bounded by $\frac{2}{L(m)}$.

This construction does not produce a joining. If position $v$ in $z$ is paired with the position occupied by the same letter in $z^{(m)}$, then the lag between the two coordinates is $\lfloor v/L(m)\rfloor$ and grows linearly.

At each sufficiently large scale $k\geq m$, the two sequences $z$ and $z^{(m)}$ have corresponding block hierarchies with the same sequence of $r(k)$ level $k$ blocks ($k$-blocks) of length $L(k)$, respectively $L_m(k)$ repeated cyclically; however, in the perturbed case, the total length of the cycle is stretched by the factor $(L(m)+1)/L(m)$.

We choose a time $p=p(k,m)$ such that, after shifting by $p$, the index of the $k$-block in the perturbed sequence $z^{(m)}$ advances modulo $r(k)$ by $0$ or $1$, whereas in the unperturbed $z$, the index advances by $s$ or $s+1$, where
\[
  s=\frac{r(k)}{L(m)}\geq 2.
\]
Hence, the two indices of $k$-blocks differ either at time $0$ or at time $p$.

Now, the point is that two $k$-blocks with different indices are far apart in edit distance. Feldman's separation estimate shows that the sum of the two length-$L(k)$ window edit costs exceeds $3/4$ on a set whose measure under every joining tends to one as $k\to\infty$. Invariance makes the two corresponding integrals equal, and letting $k\to\infty$ yields
\[
  \fjoin(\mu_m,\mu_0)\geq\frac{3}{8}.
\]
Section~\ref{subsec:outline} provides the detailed outline.

\subsection{Kakutani equivalence and the edit distance}
\label{subsec:intro-history}

Kakutani~\cite{kakutani1943} introduced the equivalence relation that now bears his name: two ergodic automorphisms $T$ and $S$ are Kakutani equivalent if there are positive-measure sets $A$ and $B$ such that the induced (first-return) transformations $T_A$ and $S_B$ are isomorphic. Abramov's formula~\cite{abramov1959} shows that inducing preserves the distinction among zero, positive finite, and infinite entropy. Feldman~\cite{feldman1976} proved that the given entropy class does not determine the Kakutani equivalence class: he exhibited Kakutani inequivalent systems among zero-entropy systems and likewise among systems of positive finite entropy. His argument replaced the Hamming distance used in Ornstein's isomorphism theory with the edit distance and led to the class of loosely Bernoulli processes. Independently, Katok developed the theory of zero-entropy loosely Bernoulli measure-preserving systems, calling them standard systems~\cite{katok1977}. Ornstein, Rudolph, and Weiss~\cite{Ornstein82equivalence} proved that, within each entropy class, the loosely Bernoulli systems form a single Kakutani equivalence class. Among aperiodic zero-entropy systems, the loosely Bernoulli systems are called loosely Kronecker; equivalently, they are the systems Kakutani equivalent to an aperiodic ergodic rotation on a compact group. We also agree that every ergodic periodic system is loosely Kronecker. The terminology follows a suggestion of Ratner reported by Feldman and Nadler~\cite{FN1979}. The edit distance is also useful for approximation: loose Bernoullicity is preserved under $\fbar$-limits~\cite{Ornstein82equivalence}. Recent work has related symbolic complexity to Kakutani inequivalence in minimal subshifts~\cite{CJKS2022}, computed Ratner's Kakutani invariant for unipotent flows~\cite{KVW-unipotent}, established anti-classification results for Kakutani equivalence~\cite{GerberKunde-anticlass}, and obtained quantitative edit-distance bounds for primitive substitution languages~\cite{best-peres2025}. On the topological side, the Feldman--Katok pseudometric of Kwietniak and {\L}\k{a}cka~\cite{kwietniak-lacka2017} is a topological analogue of the symbolic edit pseudometric for arbitrary topological dynamical systems. García-Ramos and Kwietniak~\cite{garcia-ramos-kwietniak2022} used it to characterise uniquely ergodic systems whose invariant measure is loosely Kronecker, and Trilles~\cite{trilles2025} obtained the corresponding result for flows.

\subsection{Further results}
\label{subsec:intro-results}

The counterexample separates coupling-based $\fcpl$ from joining-based $\fjoin$, but it does not create further ambiguity within either class. Each of~\eqref{eq:intro-fcpl} and~\eqref{eq:intro-fjoin} has six natural variants, obtained by varying the positions of the infimum and the integral and by using either the limit inferior or the limit superior. Theorem~\ref{thm:main_couplings_thm} shows that the six coupling-based variants $\fcpl^1,\ldots,\fcpl^6$ of $\fcpl$ are mutually equivalent, with universal multiplicative constants, for arbitrary shift-invariant measures. For the joining-based variants, the conclusion is stronger: Theorem~\ref{thm:joining-equality} shows that all six variants of $\fjoin$ are equal. In particular, Corollary~\ref{cor:joining-limit} shows that the sequence
\[
  n\longmapsto \inf_{\lambda\in\Jng(\mu,\nu)}\int\fw_n\,d\lambda
\]
converges and that its limit equals its infimum over $n\geq 1$.

The two corresponding topologies are distinct. 

Theorem~\ref{thm:lk} identifies a class on which all the variants
agree. If one of $\mu,\nu$ is loosely Kronecker, then
\[
\fcpl(\mu,\nu)=\fcpl^i(\mu,\nu)=\fjoin(\mu,\nu)
\qquad(i=1,\ldots,6).
\]

The proof uses a transport inequality together with the concentration of long names in a loosely Kronecker process.  
We do not know whether $\fcpl(\mu,\nu)=\fjoin(\mu,\nu)$ holds
when $\mu$ is loosely Bernoulli with positive entropy.  
We also do not know whether, for every such ergodic measure $\mu$ and every $\varepsilon>0$, there exists $\delta>0$ such that
\[
  \fcpl(\mu,\nu)<\delta
  \quad\Longrightarrow\quad
  \fjoin(\mu,\nu)<\varepsilon
\]
for every ergodic measure $\nu$; see Question~\ref{que:positive-entropy}.

\subsection{Organisation of the paper} Section~\ref{sec:defs} gives the definitions, states the main theorem, and outlines its proof. Sections~\ref{sec:feldman}--\ref{sec:divergence} construct the measures and prove Theorem~\ref{thm:main}. Section~\ref{sec:couplings} compares the coupling-based variants, Section~\ref{sec:joinings} proves the equality of the joining-based variants, 

and the final section proves equality of all coupling and joining
variants whenever at least one of the two measures is loosely
Kronecker.

 The appendix collects the transport and frequency estimates used in the paper.



\section{Definitions and the main result}\label{sec:defs}

\subsection{Words and the normalized edit distance}
We write $\N=\{0,1,2,\dots\}$.
Throughout, $\alf$ is a finite alphabet, $\alf^n$ is the set of words over $\alf$ of length $n\in\N$, and $\FS$ is the full shift over $\alf$. We endow $\FS$ with the product topology induced by taking the discrete topology on $\alf$. Let $\alf^*$ be the set of all (finite) words over $\alf$. We denote the shift map by $\sigma$. For $x\in\FS$ or a sufficiently long word $x$, and $0\le s\le t$, we write $x_{[s,t)}=x_s x_{s+1}\ldots x_{t-1}$. A \emph{factor} of a word $w$ is a subword occupying consecutive positions; that is, every factor of $w$ has the form $w_{[s,t)}$ for some $0\le s\le t\le |w|$. For a word $w$ over $\alf$ and $n\in\Nat$, we write $w^n$ for the
concatenation of $n$ copies of $w$ and refer to $w^n$ as a
\emph{power} of $w$ (the $n$-th power). Formally, $w^0$ is the empty
word and $w^{n+1}=w^n w$. In particular, $|w^n|=n|w|$ and
$(w^n)_j = w_{j \bmod |w|}$ for $0\le j<n|w|$.

The \emph{lower density} of a set $N\subseteq\Nat$ is $\lowdens(N)=\liminf_n \abs{N\cap[0,n)}/n$.

\begin{defi}\label{def:match}
A \emph{match} between nonempty words $u\in\alf^{n}$ and $v\in\alf^{m}$ is a strictly increasing bijection $\pi\colon \Dom(\pi)\to\operatorname{Rng}(\pi)$ between a set $\Dom(\pi)\subseteq\{0,\ldots,n-1\}$ of indices of $u$ and a set $\Rng(\pi)\subseteq\{0,\ldots,m-1\}$ of indices of $v$, such that at matched positions we see the same letter: $u_s=v_{\pi(s)}$ for every $s\in\Dom(\pi)$. The \emph{normalized edit distance} between $u$ and $v$ is
\begin{equation}\label{eq:edit-gen}
\fw(u,v)
\;=\;
1-\max_{\pi}\frac{\abs{\Dom(\pi)}}{\max\{n,m\}},
\end{equation}
where the maximum is over all matches $\pi$ between $u$ and $v$.
Equivalently,
\[
\fw(u,v)
=
1-\frac{\operatorname{LCS}(u,v)}{\max\{|u|,|v|\}} .
\]
\end{defi}

We write $\pi_{\max}(u,v)$ for a match of maximal cardinality
(for each pair of words, we fix one choice).
For words $u$ and $v$ of equal length $n>0$, formula
\eqref{eq:edit-gen} becomes
\begin{equation}\label{eq:equal-length}
\fw(u,v)
=
1-\frac{\abs{\Dom(\pi_{\max}(u,v))}}{n}
=
\frac{n-\operatorname{LCS}(u,v)}{n}.
\end{equation}
Thus, on words of equal length, our normalization coincides with the
usual normalization
\[
1-\frac{2\,\operatorname{LCS}(u,v)}{|u|+|v|}.
\]
In particular, all estimates from the literature used below, including
Feldman's estimates, are unchanged, since they are applied only to
words of equal length.

The advantage of \eqref{eq:edit-gen} is that $\fw$ is a metric on the
set of nonempty finite words. It also satisfies a useful concatenation
inequality; see Lemma~\ref{lem:concat-fw} below.

For $x,y\in\FS$ and $\ell\ge 1$, we extend $\fw$ by comparing prefixes, that is, we set
\[
\fw_\ell(x,y)\;=\;\fw\bigl(x_{[0,\ell)},\,y_{[0,\ell)}\bigr).
\]
Each $\fw_\ell$ is a pseudometric on $\FS$ depending only on the first $\ell$ coordinates; in particular, $\fw_\ell$ is continuous on $\FS\times\FS$.

\subsection{Two distances on invariant measures}

Let $\mu,\nu$ be Borel probability measures on $\FS$ or $\alf^n$ for some $n\ge 1$. A \emph{coupling} of $\mu$ and $\nu$ is a probability measure on the product space (respectively, $\FS\times\FS$ or $\alf^n\times\alf^n$) whose marginals are $\mu$ and $\nu$; the set of all couplings of $\mu$ and $\nu$ is denoted  $\Coup(\mu,\nu)$.  A \emph{joining} of shift-invariant measures $\mu$ and $\nu$ on $\FS$ is their coupling, which is invariant under $\sigma\times\sigma$; the set of all joinings of $\mu$ and $\nu$ is denoted $\Jng(\mu,\nu)$. If  $\mu$ and $\nu$ are $\sigma$-invariant, then $\Jng(\mu,\nu)$ contains $\mu\times\nu$. Define
\begin{gather}
\fcpl(\mu,\nu)=\;\limsup_{n\to\infty}\ \inf_{\xi\in\Coup(\mu,\nu)}\int \fw_n\,d\xi,\label{eq:fcpl}
\\
\fjoin(\mu,\nu)=\;\limsup_{n\to\infty}\ \inf_{\lambda\in\Jng(\mu,\nu)}\int \fw_n\,d\lambda. \label{eq:fjoin}   
\end{gather}
Both functions $\fcpl$ and $\fjoin$ are metrics on the set of invariant measures. 

For a Borel probability measure $\mu$ on $\FS$ and $n\ge 1$, the \emph{$n$-marginal}
of $\mu$ is the distribution $\mu_n$ of $x_0^{n-1}$ under $\mu$, which is the measure
on $\alf^n$ given by $\mu_n(u)=\mu([u])$ for $u\in\alf^n$. Clearly, the projection
$\FS\times \FS\ni(x,y)\mapsto(x_0^{n-1},y_0^{n-1})\in \alf^n\times \alf^n$ maps $\Coup(\mu,\nu)$ onto $\Coup(\mu_n,\nu_n)$.

In the definition of $\fcpl$ given by \eqref{eq:fcpl} it makes no difference whether the infimum is taken over couplings of $\mu$ and $\nu$ or over couplings of $\mu_n$ and $\nu_n$, because $\fw_n(x,y)$ depends only on $(x_0^{n-1},y_0^{n-1})$. That is, by Lemma \ref{lem:coupling-extension}, we have that \eqref{eq:fcpl} is the same as
\[
\fcpl(\mu,\nu)=\;\limsup_{n\to\infty}\ \min_{\xi\in\Coup(\mu_n,\nu_n)}\int \fw_n\,d\xi.
\]
Recall that $\dbar_n$ is given by \eqref{eq:dbar-n}. Ornstein's
$\dbar$-metric for shift-invariant $\mu$ and $\nu$ on $\FS$ satisfies
(see \cite[\S I.9.b]{Sh91})
\[
\dbar(\mu,\nu)=\;\limsup_{n\to\infty}\ \min_{\xi\in\Coup(\mu_n,\nu_n)}\int \dbar_n\,d\xi=\min_{\xi\in\Jng(\mu,\nu)}\int \dbar_1\,d\xi.
\]
Note that we also have
\[
\limsup_{n\to\infty}\ \min_{\xi\in\Coup(\mu_n,\nu_n)}\int \dbar_n\,d\xi\le \limsup_{n\to\infty}\ \min_{\xi\in\Jng(\mu,\nu)}\int \dbar_n\,d\xi
=\min_{\xi\in\Jng(\mu,\nu)}\int \dbar_1\,d\xi.
\]
The reason for the last equality is that the Hamming cost is additive
along the orbit, that is, for every $n\ge 1$, we have
\[
  n\dbar_n
  =
  \sum_{j=0}^{n-1}
  \dbar_1\circ(\sigma\times\sigma)^j.
\]
For each $n$, let
$\xi_n\in\Coup(\mu_n,\nu_n)$ minimise
$\int\dbar_n\,d\xi_n$. Using
Lemma~\ref{lem:coupling-extension}, we extend $\xi_n$ to a coupling
$\widehat\xi_n\in\Coup(\mu,\nu)$ and set
\[
  \eta_n
  :=
  \frac1n\sum_{j=0}^{n-1}
  (\sigma\times\sigma)^j_*\widehat\xi_n .
\]
Since $\mu$ and $\nu$ are shift-invariant, $\eta_n$ has marginals
$\mu$ and $\nu$, and
\[
  \int\dbar_1\,d\eta_n
  =
  \int\dbar_n\,d\widehat\xi_n
  =
  \int\dbar_n\,d\xi_n.
\]
Choose a subsequence along which the last quantities converge to
their limit superior and $\eta_n$ converges weakly$^*$ to some
$\eta$. Since
\[
  (\sigma\times\sigma)_*\eta_n-\eta_n
  =
  \frac1n\bigl(
    (\sigma\times\sigma)^n_*\widehat\xi_n-\widehat\xi_n
  \bigr),
\]
the measure $\eta$ is a joining of $\mu$ and $\nu$. Hence
\[
  \min_{\lambda\in\Jng(\mu,\nu)}
  \int\dbar_1\,d\lambda
  \le
  \limsup_{n\to\infty}
  \min_{\xi\in\Coup(\mu_n,\nu_n)}
  \int\dbar_n\,d\xi.
\]
Conversely, the $n$-block projection of every joining is a coupling
of $\mu_n$ and $\nu_n$, and for every joining $\lambda$,
\[
  \int\dbar_n\,d\lambda=\int\dbar_1\,d\lambda.
\]
This gives the reverse inequality and proves the equality.

Now, since $\fw_n\le \dbar_n$ for every $n\ge 1$, the inequalities yield $\int\fw_n\,d\xi\le\int\dbar_n\,d\xi$ for every $\xi\in\Jng(\mu,\nu)$, so
\begin{equation}\label{ineq:fjoin-dbar}
\fjoin(\mu,\nu)=\;\limsup_{n\to\infty}\ \inf_{\lambda\in\Jng(\mu,\nu)}\int \fw_n\,d\lambda
\le \limsup_{n\to\infty}\ \min_{\xi\in\Jng(\mu,\nu)}\int \dbar_n\,d\xi=\dbar(\mu,\nu).
\end{equation}
The following identity \eqref{eq:tv-ot} comes from the solution of the Kantorovich problem on $\FS$ for the discrete ($0$--$1$ valued) cost
$c(x,y)=\one_{x\neq y}$, i.e.\ the cost is the characteristic function of the complement of the diagonal
$\Delta=\{(x,x):x\in \FS\}$. Write $\bs$ for the sigma-algebra of Borel sets on $\FS$. If $\mu,\nu$ are Borel probability measures on $\FS$, then
\begin{equation}\label{eq:tv-ot}
\dTV(\mu,\nu)
  := \sup_{A\in\bs}\bigl|\mu(A)-\nu(A)\bigr|
  = \min_{\pi\in\Coup(\mu,\nu)}\pi(\Delta^c)
  = \min_{\pi\in\Coup(\mu,\nu)}\int\one_{x\neq y}\,d\pi.
\end{equation}
On measures on $\alf^n$, we define $\dTV$ analogously.
 
\begin{rem} The \emph{total variation distance} for $\mu,\nu$ as above is usually defined as $\|\mu-\nu\|_{\mathrm{TV}}:=|\mu-\nu|(\FS)$, where $|\mu-\nu|$ denotes the total-variation measure of the signed
measure $\mu-\nu$. Replacing $\dTV$ by $\|\cdot\|_{\textrm{TV}}$ requires a
factor $2$ on the right-hand side of \eqref{eq:tv-ot}, because
\[
  \|\mu-\nu\|_{\mathrm{TV}}
\;=\;2\inf_{\pi\in\Coup(\mu,\nu)}\pi\bigl(\{(x,y):x\neq y\}\bigr),
\]
and the infimum is attained.

Put
\[
  \lambda:=\mu\wedge\nu
  :=\frac12\bigl(\mu+\nu-|\mu-\nu|\bigr).
\]
Equivalently, if $\tau:=\mu+\nu$, then
\[
  \frac{d\lambda}{d\tau}
  =
  \min\left\{
    \frac{d\mu}{d\tau},
    \frac{d\nu}{d\tau}
  \right\}.
\]
Then
\[
  \mu-\lambda=(\mu-\nu)^+,
  \qquad
  \nu-\lambda=(\nu-\mu)^+,
\]
so $\mu-\lambda$ and $\nu-\lambda$ are mutually singular nonnegative
measures of common total mass
\[
  \delta:=1-\lambda(\FS)=\dTV(\mu,\nu).
\]
If $\delta=0$, then
$\pi^{\star}=(\mathrm{id},\mathrm{id})_{*}\mu$; if $\delta>0$, then
\[
  \pi^{\star}
  \;=\;(\mathrm{id},\mathrm{id})_{*}\lambda
  \;+\;\tfrac1\delta\,(\mu-\lambda)\otimes(\nu-\lambda)
\]
is a coupling of $\mu$ and $\nu$ with $\pi^{\star}(\Delta^{c})=\delta$; it is the
\emph{maximal (optimal) coupling}. 

Alternatively, $\Delta$ is closed in $\FS\times\FS$, so
$\one_{\Delta^c}$ is bounded and lower semicontinuous, and the standard Kantorovich existence theorem applies verbatim to the Polish space $\FS$.
\end{rem}

For each $n\ge 1$, we have $\dbar_n\le\mathbf{1}_{x_{[0,n)}\neq y_{[0,n)}}\le \one_{x\neq y}$. Let $\bar\pi$ be a coupling realising the minimum in \eqref{eq:tv-ot}. Hence, for every $n\ge 1$, we have
\[\inf_{\xi\in\Coup(\mu,\nu)}\int \dbar_n\,d\xi\le 
\int\mathbf{1}_{x_{[0,n)}\neq y_{[0,n)}}\,d\bar\pi\le \int\one_{x\neq y}\,d\bar\pi=\dTV(\mu,\nu).
\]
Taking the limit superior,  for shift-invariant $\mu,\nu$ on $\FS$, we have
\begin{equation}\label{ineq:dbar-dtv}
\dbar(\mu,\nu)=\limsup_{n\to\infty}\min_{\xi\in\Coup(\mu,\nu)}\int \dbar_n\,d\xi\le\min_{\xi\in\Coup(\mu,\nu)}\int \one_{x\neq y}\,d\xi=\dTV(\mu,\nu).
\end{equation}

Let $\varrho$ be the metric compatible with the weak$^*$ topology given by \eqref{eq:rho}. Using \eqref{ineq:rho-fcpl-fjoin}, \eqref{ineq:fjoin-dbar}, and  \eqref{ineq:dbar-dtv}, we obtain
\begin{equation}\label{eq:trivial-ineq}
\varrho\le \fcpl\;\le\;\fjoin\;\le \dbar\le\;1 .
\end{equation}

Consequently, topologies given by $\fcpl$, $\fjoin$, and $\dbar$ sit strictly between the weak$^{*}$ and the
norm topology: convergence in total variation implies $\dbar$-convergence, which implies $\fjoin$-convergence, which implies $\fcpl$-convergence, the latter implying weak$^{*}$ convergence. All implications, except the one between $\fjoin$- and $\fcpl$-convergence, are known to be strict. Our main result proves that the latter implication is also strict. 

The quantity $\fcpl$ is the distance commonly called the $\fw$-distance and its topological counterpart is the Feldman--Katok distance (see, e.g., \cite{kwietniak-lacka2017}); $\fjoin$ is its natural ``ergodic-theoretic'' counterpart.

\subsection{The main theorem}
 
\begin{thm}\label{thm:main}
There are: a finite alphabet $\alf$, a sequence of ergodic measures $(\mu_m)_{m=0}^\infty$ on $\FS$, and a strictly increasing sequence of positive integers $(L(m))_{m=1}^\infty$, such that for every $m\ge1$ we have
\[
\fcpl(\mu_m,\mu_0)\;\le\;\frac{2}{L(m)}
\qquad\text{while}\qquad
\fjoin(\mu_m,\mu_0)\;\ge\;\frac38 .
\]
\end{thm}
 
\begin{cor}\label{cor:topologies}
The metrics $\fcpl$ and $\fjoin$ induce different topologies on the set of ergodic measures of a full shift; by \eqref{eq:trivial-ineq}, the $\fcpl$-topology is \emph{strictly coarser} than the $\fjoin$-topology.
\end{cor}
 
\begin{proof}[Proof of the Corollary \ref{cor:topologies} from the Theorem]
The sequence $(\mu_m)_{m=1}^\infty$ converges to $\mu_0$ with respect to $\fcpl$, but it does not converge to $\mu_0$ with respect to $\fjoin$.
\end{proof}
 
\begin{rem}
This is in stark contrast with Ornstein's $\bar d$-distance. The latter is defined in the same two ways as presented in \eqref{eq:fcpl}--\eqref{eq:fjoin} but with the normalised Hamming distance in place of the edit distance. For $\bar d$-metric, coupling and joining versions \emph{coincide} (see \cite{Ornstein82equivalence}). The proof below makes it clear why the edit distance behaves differently: $\fw_\ell$ forgives a global time change, so a coupling may re-synchronise two systems running at slightly different speeds, while a joining, being invariant, must keep paying for the accumulating time lag.
\end{rem}
 
\subsection{Outline of the construction and of the proof}\label{subsec:outline}
 
To find the ergodic measures $(\mu_m)_{m=0}^\infty$ required to prove Theorem \ref{thm:main} we modify the construction of Feldman's classical example \cite{feldman1976} of an ergodic system that is not loosely Bernoulli. Feldman's construction is based on the observation that for $\alf=\{a,b\}$ the words 
\begin{align*}
  (ab)^8,\qquad (a^2b^2)^4,\qquad (a^4b^4)^2,\qquad (a^8b^8)^1.
\end{align*}
are far apart from each other in the edit metric.

Instead of constructing measures, for each $m\in\N$ we define a sequence $z^{(m)}$ that is generic for the invariant measure $\mu_m$.
The sequence $z=z^{(0)}$ determining $\mu_0$ is built hierarchically. At step $k+1$, we have $r(k)$ blocks $\alpha_{k,0}$, \ldots, $\alpha_{k,r(k)-1}$ from the step $k$ of a common length $L(k)$. We use them to get $(k{+}1)$-blocks. Each $(k{+}1)$-block is a concatenation of a huge number of repetitions (powers) of a ``long cycle'', while the long cycle is a tour through ``short cycles'', and each short cycle consists of repetitions (powers) of the $k$-blocks $\alpha_{k,0}$, $\alpha_{k,1}$, \dots, $\alpha_{k,r(k)-1}$, in this order. All $(k{+}1)$-blocks again have a common length $L(k{+}1)$. Feldman's key estimate states that distinct $k$-blocks are almost maximally far apart in the edit distance, and this persists for their powers. So, at every scale $k$, reading $z$ through a sliding window of length $L(k)$ shows, for most of the time, a power of a single $k$-block, say $\alpha_{k,j}$,  and the index $0\le j<r(k)$ of that block travels cyclically through $0,1,\dots,r(k)-1$, like on a carousel.

For $m\ge 1$, the sequence $z^{(m)}$ is a perturbation of $z$. We obtain it from $z$ by inserting an additional symbol $0$, called a
\emph{spacer}, after every $L(m)$ letters. The insertion does not
disturb the hierarchical structure; it only stretches it. For every
$k\ge m$, the $k$-blocks of $z^{(m)}$ are the $k$-blocks of $z$ with
the spacers inserted, and every structural length (the block length,
the lengths of the short and the long cycles) is multiplied by
$\tfrac{L(m)+1}{L(m)}$. In particular, a sliding window of length
$L(k)$ moved along $z^{(m)}$ still shows, most of the time, a power of
a single $k$-block, and the index of that block still travels
cyclically through $0,1,\dots,r(k)-1$; the carousel of $z^{(m)}$
merely turns slower than that of $z$, by the factor
$\tfrac{L(m)+1}{L(m)}$. 
Since the two sequences agree along the natural correspondence between
the positions of $z$ and the non-spacer positions of $z^{(m)}$, we
complete this correspondence on long initial intervals to a permutation.
Averaging over all positions then gives empirical measures whose two
marginals are exactly the full orbit empirical measures of $z$ and
$z^{(m)}$. Passing to a weak$^*$ limit therefore produces directly a
coupling of $\mu_0$ and $\mu_m$, and the spacer proportion gives
$\fcpl(\mu_m,\mu_0)\le 2/L(m)$
(Section~\ref{sec:coupling}); in particular, $\mu_m\to\mu_0$ in
$\fcpl$.

For the joining bound, we compare the two sequences before and after a
common time shift $p$ (depending on $k$ and $m$), chosen as the sum of
the long-cycle lengths of all the $(k{+}1)$-blocks of $z^{(m)}$. This
choice makes the shift by $p$ almost invisible in $z^{(m)}$ at scale
$k$: inside whichever $(k{+}1)$-block of $z^{(m)}$ a position lies,
shifting by $p$ amounts to a whole number of long cycles of that
block, up to an error shorter than a single short cycle, so the index
of the $k$-block seen in the window advances only by $0$ or $1
\pmod{r(k)}$. In $z$, however, the same $p$ letters cover more ground:
since we arrange that $L(m)$ divides $r(k)$,  taking $s:=r(k)/L(m)$, we see a stretch of $z^{(m)}$
containing $r(k)$ of its $k$-blocks has exactly the length of $r(k)+s$
$k$-blocks of $z$, and it is this excess that the shift by $p$
registers in $z$: the index seen in the window advances by $s$ or
$s+1 \pmod{r(k)}$ (Section~\ref{sec:localization}). In short,
shifting by $p$ leaves the carousel of $z^{(m)}$ essentially in place,
while the faster carousel of $z$ overshoots by roughly $s$ positions.
Consequently, if a pair of positions in $z$ and $z^{(m)}$ shows
matching block indices at time $0$, then at time $p$ the indices
differ by roughly $s\ge 2$, and Feldman's estimate makes the
corresponding windows $\tfrac34$-separated in the edit distance
(Sections~\ref{sec:separation} and~\ref{sec:divergence}). A joining
$\lambda$ is invariant under $\sigma\times\sigma$, so
\[
\int \fw_{L(k)}(x,y)\,d\lambda(x,y)=\int \fw_{L(k)}(\sigma^p (x),\sigma^p (y))\,d\lambda(x,y) ,
\]
while the two integrands sum to more than $\tfrac34$ on most pairs;
hence $\int\fw_{L(k)}\,d\lambda\gtrsim\tfrac38$. A coupling is bound
by no such invariance: it may align the two sequences at time $0$ once
and for all, and it is never forced to compare them at time $p$. This is exactly what happens to the coupling constructed in
Section~\ref{sec:coupling}.

\section{Feldman's system and its spacer perturbations}\label{sec:feldman}
 
\subsection{Parameters}\label{subsec:parameters}
 
Fix a sequence of integers $r(0),r(1),r(2),\dots$, each of which is a power of $2$ satisfying
\begin{equation}\label{eq:r-growth}
r(k)\;>\;200\cdot 2^{k+2}\qquad(k\ge0).
\end{equation}
In particular, $r(k)>800$ for all $k$, and we may (and do) also require $r(k)\to\infty$ monotonically. The block lengths $L(k)$ defined below satisfy $L(0)=1$ and $L(k+1)=r(k)^{2r(k+1)+3}L(k)$, so each $L(k)$ is a power of $2$ as well. This yields the following consequence, which we note for further reference.
 
\begin{lem}[Compatibility of scales]\label{lem:parameters}
For every $m\ge1$ there is $k_0(m)$ such that for all $k\ge k_0(m)$ we have
\[
L(m)\mid r(k)\qquad\text{and}\qquad r(k)\ge 2L(m).
\]
\end{lem}
 
\begin{proof}
Both $L(m)$ and $r(k)$ are powers of $2$ and $r(k)\to\infty$, so as soon as $r(k)\ge 2L(m)$ we also have $L(m)\mid r(k)$.
\end{proof}

\subsection{Blocks and their structure}\label{subsec:blocks}
\subsubsection*{Initial step.} We fix the alphabet for the counterexample. 
Choose $r(0)>800$ and pairwise distinct symbols (letters)
\[
  0,\alpha_{0,0},\ldots,\alpha_{0,r(0)-1}
\]
and set
\[
  \alf:=\{0,\alpha_{0,0},\ldots,\alpha_{0,r(0)-1}\}.
\]
The symbols $\alpha_{0,0},\ldots,\alpha_{0,r(0)-1}$ are the
$0$-blocks, of length $L(0)=1$; the symbol $0$ is reserved for the
spacer perturbations of Section~\ref{subsec:spacers}.

\subsubsection*{Inductive step.} Given the $k$-blocks $\alpha_{k,0}$, \dots, $\alpha_{k,r(k)-1}$, all of length $L(k)$, define, for $0\le i<r(k+1)$, the $(k{+}1)$-blocks
\begin{equation}\label{eq:block-def}
\alpha_{k+1,i}\;=\;\Bigl[\ \alpha_{k,0}^{\,N_i}\ \alpha_{k,1}^{\,N_i}\cdots\ \alpha_{k,r(k)-1}^{\,N_i}\ \Bigr]^{E_i},
\end{equation}
where $N_i=r(k)^{2(i+1)}$ and $E_i=r(k)^{2(r(k+1)-i)}$.
Note that each $(k{+}1)$-block has the following structure: it is a power of some word obtained as a concatenation of powers of all $k$-blocks. We introduce formal names for the two levels of periodic structures visible in \eqref{eq:block-def}. We have
\begin{itemize}
\item the \emph{short cycles}   $\alpha_{k,a}^{\,N_i}$ for $0\le a<r(k)$ and $0\le i<r(k+1)$. 
For each fixed $i$, all short cycles indexed by $a$ have the common length
\[
c(k,i)\;:=\;N_i\,L(k)\;=\;r(k)^{2i+2}L(k);
\]
\item the \emph{long cycle}  $\alpha_{k,0}^{N_i}\cdots\alpha_{k,r(k)-1}^{N_i}$, for $0\le i<r(k+1)$. 
Similarly, for a  fixed $i$, all long cycles have a common length equal to $r(k)\,c(k,i)=r(k)^{2i+3}L(k)$.

\end{itemize}
Finally, for $0\le i<r(k+1)$, the block $\alpha_{k+1,i}$ consists of $E_i$ repetitions of the long cycle, so all $(k{+}1)$-blocks have the common length
\begin{equation}\label{eq:L-recursion}
L(k+1)\;=\;E_i\cdot r(k)\cdot c(k,i)\;=\;r(k)^{2r(k+1)+3}\,L(k),
\end{equation}
which is indeed independent of $i$.

The heart of Feldman's construction is the following observation,
generalising the familiar phenomenon that the words $(ab)^8$ and
$(a^2b^2)^4$ have the same letter frequencies but are separated in
edit distance: their longest common subsequence has length~$12$,
so $\bar f((ab)^8,(a^2b^2)^4)=1/4$.
Feldman's blocks exhibit this behaviour at all scales.
 
\begin{pro}[Feldman's separation lemma, re-indexed]
\label{pro:feldman}
If $k\geq 0$, $t\geq 1$, and $0\leq i<i'<r(k)$, then
\[
  \fw\bigl(\alpha_{k,i}^{\,t},\alpha_{k,i'}^{\,t}\bigr)
  \geq
  1-\frac18\left(1-\frac1{2^k}\right)
  >
  \frac78.
\]
\end{pro}

\begin{proof}
Feldman proves the corresponding estimate, and in fact, the stronger
version with arbitrary positive powers on the two sides, in
\cite[proof of Theorem~4, Step~I, pp.~34--35]{feldman1976}.
His indices are numbered from $1$.  We use the same induction but starting from $0$.  The base case is immediate: distinct
$0$-blocks are distinct letters, so positive powers of two distinct
$0$-blocks have fit zero.  The inductive step is unchanged after
replacing Feldman's $N(n)$ with $r(k)$ and his indices
$1,\ldots,N(n)$ with $0,\ldots,r(k)-1$.  Its numerical hypothesis is
precisely $r(k)>200\cdot 2^{k+2}$.
Feldman uses the normalization
\[
1-\frac{2\,\operatorname{LCS}(u,v)}{|u|+|v|},
\]
which agrees with \eqref{eq:edit-gen} for words of equal length and is no larger than our normalization in general.
\end{proof}

We record the resulting coordinate description.
 
\begin{fact}\label{fact:anatomy}
For $0\le i<r(k+1)$, the block $\alpha_{k+1,i}$ is the concatenation of $L(k+1)/c(k,i)$ short cycles starting at position $0$; the $t$-th of them (counting from $t=0$) is $\alpha_{k,a}^{\,N_i}$ with $a=t\bmod r(k)$. In particular, a position $0\le j<L(k+1)$ belongs to the short cycle with index
\[
a(j)\;=\;\Floor{\,j/c(k,i)\,}\bmod r(k).
\]
\end{fact}

We will also need to count occurrences of $k$-blocks inside higher-level blocks. Say that a word $w$ is a \emph{concatenation of $k$-blocks} if $w=\beta_0\beta_1\cdots\beta_{n-1}$ with each $\beta_q\in\{\alpha_{k,0},\dots,\alpha_{k,r(k)-1}\}$. Since all $k$-blocks have the common length $L(k)$, such a decomposition, if it exists, is unique: necessarily $n=\abs{w}/L(k)$ and $\beta_q=w_{[\,qL(k),\ (q+1)L(k)\,)}$. We may therefore speak of \emph{the} number of such $0\le q<n$ that $\beta_q$ equal to a given $k$-block; note that this counts occurrences in the decomposition, not arbitrary occurrences as a factor of $w$.
 
\begin{fact}[Frequency count]\label{fact:frequency}
 For every $K>k$, each $K$-block is a concatenation of $L(K)/L(k)$ $k$-blocks, of which exactly $\frac1{r(k)}\cdot L(K)/L(k)$ are equal to $\alpha_{k,a}$, for every $0\le a<r(k)$ and independently of the index of the $K$-block.
\end{fact}
 
\begin{proof}
The case $K=k+1$ follows directly from \eqref{eq:block-def}. Fix $0\le i<r(k+1)$. 
Let $0\le a<r(k)$. The block $\alpha_{k+1,i}$ is a concatenation of $L(k+1)/L(k)=r(k)^{2r(k+1)+3}$ $k$-blocks.  Given $0\le a<r(k)$, exactly
\[
N_i\,E_i\;=\;r(k)^{2(i+1)}\cdot r(k)^{2(r(k+1)-i)}\;=\;r(k)^{2r(k+1)+2}
\]
of these blocks are equal to $\alpha_{k,a}$. Namely, there are $N_i$ occurrences of $\alpha_{k,a}$ inside each of the $E_i$ long cycles of \eqref{eq:block-def}. Since this count depends neither on $a$ nor on $i$, each $k$-block appears among $L(k+1)/L(k)$ $k$-blocks of every $(k{+}1)$-block with the frequency
\[
{N_i\,E_i}\frac{L(k)}{L(k+1)}\;=\;\frac1{r(k)}.
\]
For the induction step, note that every $(K{+}1)$-block is, by \eqref{eq:block-def}, a concatenation of $L(K+1)/L(K)$ $K$-blocks; looking at the decomposition of each of these $K$ blocks into $k$-blocks and using the inductive hypothesis, we express the $(K{+}1)$-block as a concatenation of $k$-blocks.  Each component $K$-block, regardless of its index, contributes $\frac1{r(k)}\cdot L(K)/L(k)$ copies of $\alpha_{k,a}$. Summing over the $L(K+1)/L(K)$ components gives us the frequency of occurrences $\frac1{r(k)}\cdot L(K+1)/L(k)$.
\end{proof}

\subsection{Defining \texorpdfstring{$z$}{z}.}
Note that for every $k\in\N$ there is a suitable power $N_0=N_0(k)=r(k)^2$ such that  $\alpha_{k,0}^{N_0}$ is a prefix of $\alpha_{k+1,0}$. Hence, the blocks $\alpha_{k,0}$ converge, as $k\to\infty$, to a sequence
\[
z\;=\;\lim_{k\to\infty}\alpha_{k,0}\;\in\;\FS .
\]

By Fact~\ref{fact:frequency}, at every scale $k$ each $k$-block makes up the same fraction $\frac1{r(k)}$ of the components in the decomposition of every higher-level block into $k$-blocks. Now, it is easy to see (and it was already noticed by Feldman \cite{feldman1976}, see also \cite{IwanikLacroix1994}) that $z$ is a generic point of an ergodic shift-invariant measure, which we call $\mu_0$. In other words, $\mu_0$ is the unique Borel probability measure on $\FS$ such that for every word $w$, we have
\[
\frac1n\,\#\bigl\{0\le j<n:\ z_{[j,j+\abs{w})}=w\,\bigr\}\;\xrightarrow[n\to\infty]{}\;\mu_0([w]).
\]

\subsection{The spacer perturbations}\label{subsec:spacers}
 
Fix $m\ge 1$. For a (finite or infinite) word $w\in \FS\cup \alf^*$, we write $L(m)\mid \abs{w}$ if the length $\abs{w}$ of $w$ is divisible by $L(m)$ or is infinite ($w\in\FS$). 

Recall that $0\in\alf$ is the symbol reserved for spacers in Section~\ref{subsec:blocks}. Let $\psi_m$ be the function inserting the letter $0$ after every $L(m)$ letters into a word $w\in \FS\cup \alf^*$ such that $L(m)\mid \abs{w}$, that is, 
\[
\psi_m(w)\;=\;w_{[0,L(m))}\,0\,w_{[L(m),2L(m))}\,0\,w_{[2L(m),3L(m))}\,0\ldots .
\]
Note that $\psi_m(uv)=\psi_m(u)\,\psi_m(v)$ whenever $\abs{u}<\infty$, $L(m)\mid\abs{u}$ and $L(m)\mid\abs{v}$. We call this property the \emph{multiplicativity} of $\psi_m$.  For $k\ge m$ and $0\le i<r(k)$, we define the \emph{(perturbed) $(k,m)$-blocks} via
\[
\bar\alpha_{k,i,m}\;:=\;\psi_m(\alpha_{k,i}) .
\]
Since every $k$-block with $k\ge m$ is a concatenation of $m$-blocks, the multiplicativity of $\psi_m$ shows that the family $(\bar\alpha_{k,i,m})_{k\ge m}$ obeys the \emph{same} recursion \eqref{eq:block-def} as the unperturbed blocks, starting from the seeds $\bar\alpha_{m,i,m}=\alpha_{m,i}\,0$. Fix $k\ge m$. Then the $(k,m)$-blocks satisfy:
\begin{enumerate}
    \item they have the common length
\[
L_m(k)\;:=\;\abs{\bar\alpha_{k,i,m}}\;=\;\frac{L(m)+1}{L(m)}\,L(k),
\]
and we have $L_m(k+1)=r(k)^{2r(k+1)+3}L_m(k)$;
\item their short cycles $\bar\alpha_{k,a,m}^{\,N_i}$ inside $\bar\alpha_{k+1,i,m}$ all have the same length
\[
\bar c(k,i)\;:=\;N_i\,L_m(k)\;=\;r(k)^{2i+2}L_m(k),
\]
\item their long cycles have length $r(k)\,\bar c(k,i)$. 
\end{enumerate}
Fact~\ref{fact:anatomy} holds for perturbed blocks: inside $\bar\alpha_{k+1,i,m}$, position $j$ belongs to the short cycle with index $\Floor{j/\bar c(k,i)}\bmod r(k)$. Similarly, Fact~\ref{fact:frequency} holds verbatim for perturbations. We state both results for completeness.

\begin{fact}\label{fact:barred-anatomy}
Let $m\ge1$ and $k\ge m$. For $0\le i<r(k+1)$, the block $\bar\alpha_{k+1,i,m}$ is the
concatenation of $L_m(k+1)/\bar c(k,i)$ short cycles starting at position $0$; the
$t$-th of them (counting from $t=0$) is $\bar\alpha_{k,a,m}^{\,N_i}$ with
$a=t\bmod r(k)$. In particular, a position $0\le j<L_m(k+1)$ belongs to the short
cycle with index
\[
\bar a(j)\;=\;\Floor{\,j/\bar c(k,i)\,}\bmod r(k).
\]
\end{fact}

\begin{fact}[Frequency count for perturbations]\label{fact:barred-frequency}
For every $K>k\ge m$, each $(K,m)$-block is a concatenation of $L_m(K)/L_m(k)$
$(k,m)$-blocks, of which exactly $\frac1{r(k)}\cdot L_m(K)/L_m(k)$ are equal to
$\bar\alpha_{k,a,m}$, for every $0\le a<r(k)$ and independently of the index of the
$(K,m)$-block.
\end{fact}

\subsection{Defining perturbed measures}
Fix $m\ge1$. Since the family $(\bar\alpha_{k,i,m})_{k\ge m}$ obeys the same recursion
as the unperturbed blocks, for every $k\ge m$, the same power $N_0=N_0(k)=r(k)^2$ is such
that $\bar\alpha_{k,0,m}^{\,N_0}$ is a prefix of $\bar\alpha_{k+1,0,m}$. Hence, the
blocks $\bar\alpha_{k,0,m}$ converge, as $k\to\infty$, to a sequence
\[
z^{(m)}\;=\;\lim_{k\to\infty}\bar\alpha_{k,0,m}\;\in\;\FS.
\]
Furthermore, since $\bar\alpha_{k,0,m}=\psi_m(\alpha_{k,0})$ for every $k\ge m$, we have
$z^{(m)}=\psi_m(z)$, i.e., $z^{(m)}$ arises from $z$ by inserting the marker $0$ after
every $L(m)$ letters. By Fact~\ref{fact:barred-frequency}, at every scale $k\ge m$ each
$(k,m)$-block makes up the same fraction $\frac1{r(k)}$ of the components in the
decomposition of every higher-level block into $(k,m)$-blocks. Hence, by the same
argument as for $z$, the sequence $z^{(m)}$ is a generic point of an ergodic
shift-invariant measure, which we call $\mu_m$. For every word $w$, we have
\[
\frac1n\,\#\bigl\{0\le j<n:\ z^{(m)}_{[j,j+\abs{w})}=w\,\bigr\}
\;\xrightarrow[n\to\infty]{}\;\mu_m([w]).
\]

 \begin{rem}
     The sequences $z$ and $z^{(m)}$ for $m\ge 1$ decompose into blocks at every scale: for every $k\ge m$,
\begin{equation}\label{eq:block-decomposition}
z=B_0B_1B_2\cdots,\qquad z^{(m)}=B'_0B'_1B'_2\cdots,
\end{equation}
where $B_q$ is the $(k{+}1)$-block of $z$ starting at the position $qL(k{+}1)$, and $B'_q$ is the $(k{+}1,m)$-block of $z^{(m)}$ starting at the position $qL_m(k{+}1)$.
\end{rem}
 
\section{Convergence in the coupling distance}\label{sec:coupling} In this section, we prove the easier half of Theorem~\ref{thm:main}.
 
\begin{pro}\label{pro:coupling-convergence}
For every $m\ge1$, we have  $\fcpl(\mu_m,\mu_0)\;\le\;\frac{2}{L(m)}$.
\end{pro}

 Fix $m\ge 1$. Recall that $z^{(m)}$ is obtained from  $z$ by inserting the $0$ symbol every $L(m)$ positions, so the positions of the inserted markers ($0$'s) in $z^{(m)}$ form an arithmetic
progression
\begin{equation}\label{eq:S-AP}
    S:=\bigl\{\,q(L(m)+1)+L(m)\ :\ q\ge0\,\bigr\}
\;=\;\bigl\{\,L(m),\ 2L(m)+1,\ 3L(m)+2,\ \dots\,\bigr\}.
\end{equation}
The function  $i\colon\Nat\to\Nat\setminus S$ 
given by 
\begin{equation}\label{eq:iv}
i(v)\;=\;v+\Floor{v/L(m)} \qquad (\text{for }v\ge0).
\end{equation}
provides us with a one-to-one correspondence between the position $v\in\N$ of $z$ and the position $i(v)$ that the letter $z_v$ occupies inside $z^{(m)}=\psi_m(z)$ (that is, $v$ is the position that would be occupied by the symbol $z^{(m)}_{i(v)}$ if all $0$'s were removed from $z^{(m)}$). In particular, the pairing function  $i$ defined in \eqref{eq:iv} establishes a (strictly increasing) enumeration of elements $\N\setminus S$ and $z^{(m)}_{i(v)}=z_v$ for all $v\in\N$.

We obtain a sequence of pairs of points 
\[
(\sigma^v(z),\ \sigma^{i(v)}(z^{(m)}))_{v=0}^\infty
\]
such that the points $\sigma^v(z)$ and $\sigma^{i(v)}(z^{(m)})$ are $\fw_\ell$-close (\emph{uniformly} in $v$; see Lemma~\ref{lem:pointwise-window}).

\begin{lem}\label{lem:pointwise-window}
For all $v\ge0$ and $\ell\ge1$, we have
\[
\fw_\ell\bigl(\sigma^{v}(z),\ \sigma^{i(v)}(z^{(m)})\bigr)\;=\;
\fw_\ell\bigl(z_{[v,v+\ell)},\ z^{(m)}_{[i(v),i(v)+\ell)}\bigr)
\;\le\;\frac1{L(m)+1}+\frac1\ell .
\]
\end{lem}
 
\begin{proof}
Consider the two words $u=z_{[v,v+\ell)}$ and $w=z^{(m)}_{[i(v),\,i(v)+\ell)}$. The positions of $w$ that are not markers carry, in order, the letters $z_v,z_{v+1},\dots,z_{v+\ell'-1}$, where $\ell'$ is the number of non-marker positions in $z^{(m)}$ over the window $[i(v),i(v)+\ell)$. Since markers occur with an exact period $L(m)+1$,
\[
\ell'\;\ge\;\ell-\Bigl(\frac{\ell}{L(m)+1}+1\Bigr)\;=\;\ell\,\frac{L(m)}{L(m)+1}-1 .
\]
Matching the $t$-th non-marker position of $w$ with the position $t$ of $u$ (for $0\le t<\ell'$) is order-preserving and letter-preserving, so it is a match of cardinality $\ell'$, whence by \eqref{eq:equal-length}
\[
\fw_\ell(u,w)\;\le\;1-\frac{\ell'}{\ell}\;\le\;\frac1{L(m)+1}+\frac1\ell . \qedhere
\]
\end{proof}

Instead of averaging only the pairs selected by the natural correspondence $i$, we
complete this correspondence on each long initial interval.  This keeps the good pairs on
most positions, while making both empirical marginals exact.

Put $L:=L(m)$.  For $q\ge1$, set
\[
M_q:=q(L+1).
\]
Among the positions in $[0,M_q)$ of $z^{(m)}$, exactly $q$ belong to $S$ and exactly
$qL$ do not.  Moreover,
\[
i\bigl([0,qL)\bigr)=[0,M_q)\setminus S.
\]
Choose any bijection
\[
\widehat i_q:[0,M_q)\longrightarrow[0,M_q)
\]
which agrees with $i$ on $[0,qL)$.  Equivalently, on the remaining $q$ source positions
$[qL,M_q)$ we complete $i$ by an arbitrary bijection onto the spacer positions
$S\cap[0,M_q)$.  Define
\begin{equation}\label{eq:lambdaN}
\lambda_q
:=
\frac1{M_q}\sum_{v=0}^{M_q-1}
\delta_{(\sigma^v (z),\,\sigma^{\widehat i_q(v)}(z^{(m)}))}.
\end{equation}

\begin{proof}[Proof of Proposition~\ref{pro:coupling-convergence}]
By construction, the first marginal of $\lambda_q$ is
\[
\frac1{M_q}\sum_{v=0}^{M_q-1}\delta_{\sigma^v (z)},
\]
whereas, because $\widehat i_q$ is a permutation of $[0,M_q)$, the second marginal is
\[
\frac1{M_q}\sum_{u=0}^{M_q-1}\delta_{\sigma^u (z^{(m)})}.
\]
Since $z$ and $z^{(m)}$ are generic for $\mu_0$ and $\mu_m$, respectively, every weak$^*$
accumulation point $\lambda$ of $(\lambda_q)$ belongs to
$\Coup(\mu_0,\mu_m)$.

Fix $\ell\ge1$.  For the first $qL$ values of $v$, we have
$\widehat i_q(v)=i(v)$, and hence Lemma~\ref{lem:pointwise-window} gives
\[
\fw_\ell\bigl(\sigma^v (z),\sigma^{\widehat i_q(v)}(z^{(m)})\bigr)
\le \frac1{L+1}+\frac1\ell.
\]
For the remaining $q$ values we use only $0\le\fw_\ell\le1$.  Therefore
\begin{align*}
\int\fw_\ell\,d\lambda_q
&\le
\frac{qL}{q(L+1)}\left(\frac1{L+1}+\frac1\ell\right)
+\frac{q}{q(L+1)}\\
&=
\frac{2L+1}{(L+1)^2}
+\frac{L}{(L+1)\ell}.
\end{align*}
Passing to a weak$^*$ accumulation point $\lambda$ and using the continuity of $\fw_\ell$ gives
\[
\int\fw_\ell\,d\lambda
\le
\frac{2L+1}{(L+1)^2}
+\frac{L}{(L+1)\ell}.
\]
Since $\lambda\in\Coup(\mu_0,\mu_m)$, taking first the infimum over all couplings and then
$\limsup_{\ell\to\infty}$ yields
\[
\fcpl(\mu_m,\mu_0)
\le
\frac{2L+1}{(L+1)^2}
<\frac2L.
\qedhere \]
\end{proof}

\begin{rem}
Lemma~\ref{lem:pointwise-window} states precisely that $z$ and $z^{(m)}$ are uniformly
close in the pseudometric $\fbar$ \emph{on points} (pseudometric uniformly equivalent on $\FS$ with the Feldman--Katok pseudometric).  The proof above turns the
natural order-preserving correspondence between their letters into a genuine coupling by
completing it arbitrarily on the spacer fraction $1/(L(m)+1)$.  Thus the marginals keeps track of the full orbit of the generic points. It gives the right measures in the limit. This is a quantitative instance of the general principle that closeness
of generic points in the Feldman--Katok pseudometric controls $\fcpl$ between the generated
measures (cf.\ \cite{kwietniak-lacka2017}). We included a self-contained argument to keep the note independent.
\end{rem}

\section{Separation of windows}\label{sec:separation}
 
Feldman's estimate (Proposition~\ref{pro:feldman}) provides a uniform lower bound for the edit distance between \emph{aligned} powers of distinct $k$-blocks. In the main argument, we will encounter windows of length $L(k)$ cut out of such powers at arbitrary offsets. We will also allow perturbations with markers. This section upgrades Proposition~\ref{pro:feldman} accordingly. The first lemma states the (obvious but useful) relative effect of the monotonicity of matches under deletions.
 
\begin{lem}[Deletion lemma]\label{lem:deletion}
Let $u,v$ be words of length $n\ge 1$ and let $u',v'$ be words of length $1\le n'< n$ obtained from $u$, respectively, $v$, by deleting $n-n'$ arbitrarily chosen letters from each. Then
\[
1-\fw(u',v')\;\le\;\frac{n}{n'}\,\bigl(1-\fw(u,v)\bigr).
\]
\end{lem}
 
\begin{proof} Transporting a match between $u'$ and $v'$ along the embeddings 
of $u'$ into $u$, and of $v'$ into $v$, yields a match between $u$ and $v$ of the same cardinality. Hence, by \eqref{eq:equal-length},
$n'\bigl(1-\fw(u',v')\bigr)=\abs{\pi_{\max}(u',v')}\le\abs{\pi_{\max}(u,v)}=n\bigl(1-\fw(u,v)\bigr)$.
\end{proof}
 
\begin{lem}[Window separation]\label{lem:window-separation}
Let $k\ge m\ge1$, let $b\ne b'$ be in $\{0,\dots,r(k)-1\}$, and let $u,v$ be words of length $L(k)$ such that $u$ is a factor of $\alpha_{k,b}^{\,2}$ and $v$ is a factor of $\alpha_{k,b'}^{\,2}$ \emph{or} of $\bar\alpha_{k,b',m}^{\,2}$. Then
\[
\fw(u,v)\;>\;\frac34 .
\]
\end{lem}
 
\begin{proof}
\emph{Case 1: $v$ is a factor of $\alpha_{k,b'}^{\,2}$.} The words $u,v$ arise from $\alpha_{k,b}^{\,2}$ and $\alpha_{k,b'}^{\,2}$ (both of length $2L(k)$) by deleting $L(k)$ letters each. Combining Lemma~\ref{lem:deletion} (with $n/n'=2$) and Proposition~\ref{pro:feldman} (with $t=2$), we obtain
\[
1-\fw(u,v)\;\le\;2\bigl(1-\fw(\alpha_{k,b}^{\,2},\alpha_{k,b'}^{\,2})\bigr)\;\le\;\frac14\Bigl(1-\frac1{2^{k}}\Bigr)\;<\;\frac14 .
\]
 
\emph{Case 2: $v$ is a factor of $\bar\alpha_{k,b',m}^{\,2}$.} Delete from $v$ all occurrences of the marker $0$. Since $\bar\alpha_{k,b',m}^{\,2}=\psi_m(\alpha_{k,b'}^{\,2})$, the resulting word $v_0$ is a factor of $\alpha_{k,b'}^{\,2}$, of length at most $L(k)$. Extend $v_0$, inside the periodic word $\alpha_{k,b'}\alpha_{k,b'}\alpha_{k,b'}\ldots$, to a factor $v_1$ of length exactly $L(k)$. Any factor of length $L(k)$ of a power of $\alpha_{k,b'}$ must be a factor of at most two consecutive copies of $\alpha_{k,b'}$, so 
Case~1 applies to $v_1$ and gives $\abs{\Dom(\pi_{\max}(u,v_1))}=L(k)\bigl(1-\fw(u,v_1)\bigr)<L(k)/4$.
 
Now, compare $u$ and $v$. The marker $0$ does not occur in $u$. Hence, any match between $u$ and $v$ only uses positions of $v$ surviving in $v_0$, and embedding $v_0$
into $v_1$ turns it into a match between $u$ and $v_1$ of the same cardinality. Therefore
\[
L(k)\bigl(1-\fw(u,v)\bigr)\;=\;\abs{\Dom(\pi_{\max}(u,v))}\;\le\;\abs{\Dom(\pi_{\max}(u,v_1))}\;<\;\frac{L(k)}4 . \qedhere
\]
\end{proof}

\section{The drift of the windows  shifted by  \texorpdfstring{$p$}{p}}\label{sec:localization}
 
Throughout this section, fix $m\ge1$ and $k\ge\max\{m,\,k_0(m)\}$. Recall that $k_0(m)$ is provided by
Lemma~\ref{lem:parameters}; hence, 
for all $k\ge k_0(m)$ we have
\[
L(m)\mid r(k)\qquad\text{and}\qquad r(k)\ge 2L(m).
\]
Therefore, setting
\[s:=\frac{r(k)}{L(m)},\quad\text{we obtain that}\quad s\in\Bigl\{2,\dots,\frac{r(k)}2\Bigr\}. 
\]
Since $k$ is fixed, we abbreviate $r=r(k)$, $L=L(k)$, $L_m=L_m(k)$, $c_i=c(k,i)=r^{2i+2}L$ and $\bar c_i=\bar c(k,i)=r^{2i+2}L_m$ for $0\le i<r(k+1)$. 
For the reasons that should soon become clear, we call $s$ the \emph{per-turn drift}.

\subsection{Localising sets}

A window of length $L$, placed at position $j$ inside a $(k{+}1)$-block, sits inside a single short cycle unless $j$ is within $L$ of a multiple of $c_i$. However, $c_i$ depends on the (unknown) index $i$ of the block. We say that the length-$L$ window at $j$ is \emph{localised} if the former holds, that is, if it is contained in one short cycle.
The crucial observation is that \emph{every} $c_i$ is a multiple of $r^2L$, so one congruence condition modulo $r^2L$ is sufficient for a position to be the starting point of a localised window in all blocks at once, regardless of $i$ (Lemma~\ref{lem:localization}). We call the set of positions satisfying this congruence condition the \emph{localising set of $z$}, and its perturbed analogue the \emph{localising set of $z^{(m)}$}. They are given by
\begin{align*}
P&\;=\;\bigl\{\,j\in\Nat:\ j\bmod r^2L\ <\ r^2L-L\,\bigr\},\\
P'&\;=\;\bigl\{\,j\in\Nat:\ j\bmod r^2L_m\ <\ r^2L_m-L\,\bigr\}.
\end{align*}
Both sets are periodic (finite unions of arithmetic progressions with common difference $r^2L$, respectively $r^2L_m$). Their asymptotic densities are $1-\tfrac{L}{r^2L}=1-\tfrac1{r^2}$ and $1-\tfrac{L}{r^2L_m}\ge1-\tfrac1{r^2}$. Note that the period of $P$ 
divides $L(k+1)$, and the period $P'$ 
divides $L_m(k+1)$.

\begin{lem}[Window localization]\label{lem:localization}
Let $0\le i<r(k+1)$.
\begin{enumerate}
    \item  If $j\in P$ satisfies $j+L\le L(k+1)$, then
\[
j\bmod c_i\;\le\;c_i-L,
\]
so the window $(\alpha_{k+1,i})_{[j,\,j+L)}$ lies inside the single short cycle of index $a(j)=\Floor{j/c_i}\bmod r$ and is, consequently, a factor of $\alpha_{k,a(j)}^{\,2}$.
\item If $j\in P'$ and $j+L\le L_m(k+1)$, then
\[
j\bmod \bar c_i\;\le\;\bar c_i-L,
\]
so the window $(\bar\alpha_{k+1,i,m})_{[j,\,j+L)}$ lies inside the single short cycle of index $\bar a(j)=\Floor{j/\bar c_i}\bmod r$ and is, consequently, a factor of $\bar\alpha_{k,\bar a(j),m}^{\,2}$.

\end{enumerate}
\end{lem} 
\begin{proof}
Since $c_i=r^{2i}\cdot r^2L$, we may write $j\bmod c_i=t\cdot r^2L+(j\bmod r^2L)$ with $0\le t< r^{2i}$. As $j\in P$, we have $j\bmod r^2L\ <\ r^2L-L$; thus, 
\[
j\bmod c_i\;<\;(r^{2i}-1)\,r^2L+\bigl(r^2L-L\bigr)\;=\;c_i-L .
\]
By Fact~\ref{fact:anatomy}, the block $\alpha_{k+1,i}$ is a concatenation of short cycles of length $c_i$, the one containing position $j$ having index $a(j)$. The bound $j\bmod c_i\le c_i-L$ just proved and $j+L\le L(k+1)$ imply that the window does not overrun the right end of that short cycle. Finally, the short cycle is a power of the word $\alpha_{k,a(j)}$ of length $L$, and a factor of length $L$ of such a power is a factor of $\alpha_{k,a(j)}^{\,2}$. The perturbed case is identical, using $\bar c_i=r^{2i}\cdot r^2L_m$, $j\in P'$, and $L\le L_m$.
\end{proof}
 
For further reference, we name the function used in the proof of Lemma~\ref{lem:localization}. For a block $\alpha_{k+1,i}$, the \emph{carousel at scale $k$} is the map
\[
a\colon\{0,\dots,L(k+1)-1\}\to\Z/r\Z,\qquad a(j)=\Floor{j/c_i}\bmod r,
\]
assigning to a position $j$ the index of the short cycle containing it (see Fact~\ref{fact:anatomy}). Equivalently, $a(j)$ is the index of the $k$-block read by a length-$L$ window placed at $j$, provided that the window is \emph{localised}; that is, contained in a single short cycle (by Lemma~\ref{lem:localization}, it suffices that $j\in P$). A non-localised window straddles two short cycles, of indices $a(j)$ and $a(j)+1 \bmod r $, and $a(j)$ then records only the left one. As $j$ increases, $a(j)$ advances by $1\bmod\ r$ each time $j$ crosses a multiple of $c_i$ and returns to its starting value after $r$ such steps; that is, over each increase of $j$ by one long-cycle length $r\,c_i$; we call such an increase one \emph{turn} of the carousel. The \emph{perturbed carousel} $\bar a(j)=\Floor{j/\bar c_i}\bmod r$ is defined identically for $\bar\alpha_{k+1,i,m}$, with one turn traversing the perturbed long-cycle length $r\,\bar c_i$. Both maps depend on the block index $i$ through $c_i$, respectively $\bar c_i$. Since every argument below fixes a single block and never varies $i$ within it, comparing $a(j)$ only with $a(j')$ or $a(j+p)$ for that same block (and, separately, with the perturbed $\bar a$ of a block of $z^{(m)}$), we suppress $i$ from the notation.

\subsection{The shift \texorpdfstring{$p$}{p} and the drift of the short-cycle index}

 For a fixed block $\alpha_{k+1,i}$, shifting the position of an $L$-block by $p$ moves the short-cycle index $a(j)$ by the \emph{drift}
\begin{align*}
&a(j+p)-a(j)\ \bmod r(k)\quad\text{for a block of }z,\\
&\bar a(j+p)-\bar a(j)\ \bmod r(k)\quad\text{for a block of }z^{(m)}.
\end{align*}
Both are computed in the Drift Lemma below. Because the two carousels turn at different rates, their drifts differ, and as we will see in Section~\ref{sec:divergence}, this discrepancy is what ultimately separates the edit distance between the blocks we see inside the windows.
 
Define
\begin{equation}\label{eq:p-def}
p\,=\,p(k,m)\,:=\,\sum_{\ell=1}^{r(k+1)} r^{2\ell+1}\,L_m
\,=\,\sum_{i=0}^{r(k+1)-1} \bigl|\text{long cycle of }\bar\alpha_{k+1,i,m}\bigr|.
\end{equation}
Note that substituting $\ell=i+1$, which runs over $\{1,\dots,r(k{+}1)\}$ as $i$ runs over $\{0,\dots,r(k{+}1)-1\}$, turns $\sum_i r^{2(i+1)+1}L_m$ into $\sum_{\ell=1}^{r(k+1)} r^{2\ell+1}L_m$. Then, the rightmost equality in \eqref{eq:p-def} follows because the long cycle of $\bar\alpha_{k+1,i,m}$ has length $r\,\bar c_i=r^{2i+3}L_m$.

The value $p$ is chosen by reverse engineering: we aim for a single property established in the Drift Lemma and used repeatedly below. Increasing an index by $p$ should correspond to a whole number of turns of the perturbed carousel (drift $\approx0$), but for the unperturbed carousel, we should drift by $s$ per whole turn (drift $\approx s$). We first explain heuristically why the value \eqref{eq:p-def} has this property.

For the \emph{perturbed} carousel (one turn is $r\,\bar c_i$ steps), the summand for $\ell=i+1$ of \eqref{eq:p-def} is exactly one turn, the summands $\ell>i+1$ are whole multiples of a turn, and the summands $\ell\le i$ sum up to less than the length of a single short cycle $\bar c_i$. Therefore, increasing $j$ by $p$ is, up to less than the length of one short cycle, a whole number of turns, and $\bar a$ almost returns to its starting value. For the \emph{unperturbed} carousel (where one turn takes $r\,c_i$ steps), the identity
\[
r\,L_m\;=\;r\,\frac{L(m)+1}{L(m)}\,L\;=\;(r+s)\,L
\]
(here $s = r/L(m)$ is used) states that advancing by a total length of $r$ perturbed $k$-blocks corresponds to a shift by the length of $r+s$ unperturbed ones. Hence, for the same summand $\ell=i+1$, one perturbed turn has the length of $r+s$ unperturbed short cycles: one unperturbed turn $r\,c_i$ \emph{plus $s$ extra short cycles}. 
The two indices, $a(j+p)$ and $\bar a(j+p)$, drift apart by $s$. The next lemma verifies this, with the ubiquitous $\pm1$ coming from the unknown offset inside a short cycle. 
 
\begin{lem}\label{lem:floor-arith}
Let $c\ge1$ and suppose $p=M+A$ with $c\mid M$ and $0\le A<c$. Then for every $j\ge0$, we have
\[
\Floor{\frac{j+p}{c}}-\Floor{\frac{j}{c}}\;\in\;\Bigl\{\frac Mc,\ \frac Mc+1\Bigr\}.
\]
\end{lem}
 
\begin{proof} It is enough to note that
$\Floor{(j+p)/c}=M/c+\Floor{(j+A)/c}$, and $\Floor{j/c}\le\Floor{(j+A)/c}\le\Floor{j/c}+1$ since $0\le A<c$.
\end{proof}
 
\begin{lem}[Drift lemma]\label{lem:drift}
For every $0\le i<r(k+1)$ and every $j\ge0$ it holds
\begin{enumerate}
\item[\textup{(a)}] 
$\displaystyle \Floor{\frac{j+p}{\bar c_i}}-\Floor{\frac{j}{\bar c_i}}\ \equiv\ \eps \pmod r$ for some $\eps\in\{0,1\}$ \textup{(perturbed drift)};
\item[\textup{(b)}] 
$\displaystyle \Floor{\frac{j+p}{c_i}}-\Floor{\frac{j}{c_i}}\ \equiv\ s+\eps \pmod r$ \ for some $\eps\in\{0,1\}$ \textup{(unperturbed drift)}.
\end{enumerate}
\end{lem}
 
\begin{proof}
(a) The summand of \eqref{eq:p-def} with index $\ell$ equals $r^{2\ell+1}L_m=r^{2\ell-2i-1}\,\bar c_i$. For $\ell\ge i+1$ the exponent $2\ell-2i-1\ge1$, so each such summand is a multiple of $r\,\bar c_i$; let $M$ be their sum, so $\bar c_i\mid M$ and $M/\bar c_i\equiv0\pmod r$. The remaining summands add up to
\[
A\;=\;\sum_{\ell=1}^{i} r^{2\ell+1}L_m\;\le\;r^{2i+1}L_m\sum_{t\ge0}r^{-2t}\;<\;2\,r^{2i+1}L_m\;=\;\frac2r\,\bar c_i\;<\;\bar c_i .
\]
Apply Lemma~\ref{lem:floor-arith}.
 
(b) Using $rL_m=(r+s)L$, the summand of \eqref{eq:p-def} with index $\ell$ equals $r^{2\ell}\,(r+s)\,L=r^{2\ell-2i-2}(r+s)\,c_i$. The summand $\ell=i+1$ is $(r+s)\,c_i$, contributing $r+s\equiv s\pmod r$; each summand with $\ell\ge i+2$ is $r^{2\ell-2i-2}(r+s)\,c_i$ with $r\mid r^{2\ell-2i-2}$, contributing $0\pmod r$. Let $M$ be the sum over $\ell\ge i+1$, so $c_i\mid M$ and $M/c_i\equiv s\pmod r$. The remaining summands of \eqref{eq:p-def} sum up to 
\[
A\;=\;\sum_{\ell=1}^{i} r^{2\ell}(r+s)L\;<\;2\,r^{2i}(r+s)L\;\le\;2\,r^{2i}\cdot\frac{3r}{2}\,L\;=\;\frac3r\,c_i\;<\;c_i,
\]
using $s\le r/2$. Apply Lemma~\ref{lem:floor-arith}.
\end{proof}

\section{Divergence in the joining distance --- the proof of the main theorem}\label{sec:divergence}
 
We keep the setting and the notation of Section~\ref{sec:localization}: $m\ge1$ is fixed, as well as $k\ge\max\{m,k_0(m)\}$, $r=r(k)$, $L=L(k)$, $L_m=L_m(k)$, $s=r/L(m)\in[2,r/2]$, and $p=p(k,m)$ as in \eqref{eq:p-def}.
First, we note an estimate that will be needed twice: since the summands of \eqref{eq:p-def} grow geometrically with ratio $r^2$ and $L_m\le\frac32L$,
\begin{equation}\label{eq:p-size}
p\;\le\;2\,r^{2r(k+1)+1}L_m\;\le\;3\,r^{2r(k+1)+1}L\;=\;\frac3{r^2}\,L(k+1).
\end{equation}
 
\subsection{Good positions and the double separation}
 
The argument compares the windows at the two times $j$ and $j+p$, so we ask that \emph{both} windows be localised and that both lie in one $(k{+}1)$-block. Define the sets of \emph{good positions} in $z$ and in $z^{(m)}$:
\begin{align*}
N&=\bigl\{\,j\in\Nat:\ j\in P,\ j+p\in P,\ j\bmod L(k+1)<L(k+1)-p-L\,\bigr\},\\
N'&=\bigl\{\,j\in\Nat:\ j\in P',\ j+p\in P',\ j\bmod L_m(k+1)<L_m(k+1)-p-L\,\bigr\}.
\end{align*}
The three conditions play distinct roles. The conditions $j\in P$ and $j+p\in P$ guarantee that the windows at time $0$, and at time $p$ are localised; both are needed because the drift comparison of Lemma~\ref{lem:drift} reads the block index off each window, which requires each to sit inside a single short cycle. The third condition, $j\bmod L(k+1)<L(k+1)-p-L$, keeps the whole interval $[j,\,j+p+L)$ inside one $(k{+}1)$-block, so that a \emph{single} block index $i$ governs both windows, and the drift lemma applies to that one block. 
Lemma~\ref{lem:abundance} shows, in particular, that $N$ and $N'$ are nonempty.
 
\begin{lem}[Double separation]\label{lem:two-time}
For all $j\in N$ and $j'\in N'$,
\[
\fw\bigl(z_{[j,\,j+L)},\ z^{(m)}_{[j',\,j'+L)}\bigr)
\;+\;
\fw\bigl(z_{[j+p,\,j+p+L)},\ z^{(m)}_{[j'+p,\,j'+p+L)}\bigr)
\;>\;\frac34 .
\]
\end{lem}
 
\begin{proof}
Consider first $z$ and $j\in N$. Let $n=j\bmod L(k+1)$. By \eqref{eq:block-decomposition} the position $j$ falls into a $(k{+}1)$-block $B=\alpha_{k+1,i}$ (for some index $i$ that we will never need to know), and since $n+p+L\le L(k+1)$, we have
\[
z_{[j,\,j+L)}=B_{[n,\,n+L)},\qquad z_{[j+p,\,j+p+L)}=B_{[n+p,\,n+p+L)} .
\]
The period $r^2L$ of $P$ divides $L(k+1)$, so $n\equiv j$ and $n+p\equiv j+p \pmod{r^2L}$; hence $n\in P$ and $n+p\in P$. By Lemma~\ref{lem:localization}, the two windows are factors of $\alpha_{k,b}^{\,2}$ and $\alpha_{k,b'}^{\,2}$ respectively, where
\[
b=\Floor{n/c_i}\bmod r,\qquad b'=\Floor{(n+p)/c_i}\bmod r,
\]
and by the drift lemma \ref{lem:drift}(b), it holds
\begin{equation}\label{eq:drift-z}
b'\;\equiv\;b+s+\eps_1\pmod r,\qquad \eps_1\in\{0,1\}.
\end{equation}
Identically, for $z^{(m)}$ and $j'\in N'$ (with $n'=j'\bmod L_m(k+1)$, blocks $\bar\alpha_{k+1,i',m}$, period $r^2L_m\mid L_m(k+1)$), Lemma~\ref{lem:localization} makes the two windows of $z^{(m)}$ factors of $\bar\alpha_{k,a,m}^{\,2}$ and $\bar\alpha_{k,a',m}^{\,2}$, and Lemma~\ref{lem:drift}(a) gives
\begin{equation}\label{eq:drift-zm}
a'\;\equiv\;a+\eps_2\pmod r,\qquad \eps_2\in\{0,1\}.
\end{equation}
 
Now distinguish two cases.
 
\emph{Case $a\not\equiv b\pmod r$.} By Lemma~\ref{lem:window-separation} (Case~2), already the first summand exceeds $\tfrac34$.
 
\emph{Case $a\equiv b\pmod r$.} Subtracting \eqref{eq:drift-zm} from \eqref{eq:drift-z}:
\[
b'-a'\;\equiv\;s+\eps_1-\eps_2\;\in\;\{s-1,\ s,\ s+1\}\pmod r .
\]
Since $2\le s\le r/2$, none of $s-1,s,s+1$ is divisible by $r$; hence $a'\not\equiv b'\pmod r$ and, by Lemma~\ref{lem:window-separation} again, the second summand exceeds $\tfrac34$.
 
In either case, the sum of the two (nonnegative) summands exceeds $\tfrac34$.
\end{proof}
 
\subsection{Good positions are abundant}
 
Define two subsets of $\FS$ by
\[
X\;=\;\bigcup_{j\in N}\bigl[\,z_{[j,\ j+p+L)}\,\bigr],
\qquad
X'\;=\;\bigcup_{j'\in N'}\bigl[\,z^{(m)}_{[j',\ j'+p+L)}\,\bigr].
\]
That is, $X$ and $X'$ are unions of cylinder sets of length $p+L$. Since there are only finitely many words of that length, $X$ and $X'$ must be \emph{clopen sets}, and so their indicator functions are continuous.
 
\begin{lem}\label{lem:abundance}
We have $\displaystyle \lowdens(N)\ \ge\ 1-\frac6{r^2}$ \ and \ $\displaystyle \lowdens(N')\ \ge\ 1-\frac6{r^2}$. Consequently
\[
\mu_0(X)\;\ge\;1-\frac6{r^2},
\qquad
\mu_m(X')\;\ge\;1-\frac6{r^2}.
\]
\end{lem}
 
\begin{proof} Note that $N=P\cap(P-p)\cap Q$ is the intersection of three periodic sets: the localising set $P$ (period $r^2L$); its translate $P-p=\{j:j+p\in P\}$ (same period); and $Q=\{j:j\bmod L(k+1)<L(k+1)-p-L\}$ (period $L(k+1)$). The conditions $j\in P$ and $j+p\in P$ each exclude a set of density $\frac1{r^2}$. The third condition, $j\in Q$, excludes a set of density
\[
\frac{p+L}{L(k+1)}\;\overset{\eqref{eq:p-size}}{\le}\;\frac3{r^2}+\frac{L}{L(k+1)}\;\le\;\frac4{r^2}.
\]
Hence $\lowdens(N)\ge1-\frac6{r^2}$, and the same computation works for $N'$ (using $L_m(k+1)\ge L(k+1)$).
 
Now, we bound the measure. Note that $\sigma^{j}(z)\in X$ for every $j\in N$ (the sequence $\sigma^j (z)$ begins with the word $z_{[j,\,j+p+L)}$). Since $\mathbf 1_X$ is continuous and $z$ is generic for $\mu_0$, we have
\[
\mu_0(X)\;=\;\lim_{n\to\infty}\frac1n\,\#\{0\le j<n:\ \sigma^j (z)\in X\,\}\ge\lowdens(N)\ge1-\frac6{r^2},
\]
and similarly for $\mu_m(X')$ using the genericity of $z^{(m)}$.
\end{proof}
 
\subsection{The lower bounds}
 
\begin{pro}\label{pro:two-time-integral}
Every coupling $\xi\in\Coup(\mu_0,\mu_m)$ satisfies
\begin{equation}\label{eq:two-time}
\int\Bigl[\ \fw_{L}(x,y)+\fw_{L}\bigl(\sigma^p x,\sigma^p y\bigr)\ \Bigr]\,d\xi(x,y)
\;>\;\frac34\Bigl(1-\frac{12}{r^2}\Bigr),
\end{equation}
and every joining $\lambda\in\Jng(\mu_0,\mu_m)$ satisfies
\[
\int\fw_{L}\,d\lambda\;>\;\frac38\Bigl(1-\frac{12}{r^2}\Bigr).
\]
\end{pro}
 
\begin{proof}
We first bound the $\xi$-mass of $X\times X'$ from below, using only that $\xi$ has marginals $\mu_0$ and $\mu_m$. The complement of $X\times X'$ is contained in $(X^{\mathrm c}\times\FS)\cup(\FS\times X'^{\mathrm c})$, and since the two coordinates of $\xi$ have laws $\mu_0$ and $\mu_m$, these two sets have $\xi$-measure $\mu_0(X^{\mathrm c})$ and $\mu_m(X'^{\mathrm c})$. By subadditivity and Lemma~\ref{lem:abundance}, we obtain
\[
\xi\bigl((X\times X')^{\mathrm c}\bigr)\;\le\;\mu_0(X^{\mathrm c})+\mu_m(X'^{\mathrm c})\;\le\;\frac6{r^2}+\frac6{r^2}\;=\;\frac{12}{r^2},
\]
so $\xi(X\times X')\ge1-\frac{12}{r^2}$. This lower bound holds for \emph{every} coupling, as only the marginals entered. Now let $(x,y)\in X\times X'$. Then $x$ begins with $z_{[j,\,j+p+L)}$ for some $j\in N$, so
\[
x_{[0,L)}=z_{[j,\,j+L)},\qquad x_{[p,\,p+L)}=z_{[j+p,\,j+p+L)},
\]
and likewise $y_{[0,L)}=z^{(m)}_{[j',\,j'+L)}$, $y_{[p,\,p+L)}=z^{(m)}_{[j'+p,\,j'+p+L)}$ for some $j'\in N'$. By Lemma~\ref{lem:two-time}, we obtain
\begin{equation}\label{ineq:int-lower-bound}
\fw_L(x,y)+\fw_L(\sigma^p x,\sigma^p y)\;>\;\frac34\qquad\text{on }X\times X'.    
\end{equation}
Since the integrand in \eqref{eq:two-time} is nonnegative everywhere, integrating \eqref{ineq:int-lower-bound} gives \eqref{eq:two-time}. If $\xi=\lambda$ is a joining, then by $(\sigma\times\sigma)$-invariance $\int\fw_L(\sigma^px,\sigma^py)\,d\lambda=\int\fw_L\,d\lambda$, so the left-hand side of \eqref{eq:two-time} equals $2\int\fw_L\,d\lambda$; dividing \eqref{eq:two-time} by $2$ gives the second inequality.
\end{proof}
 
\begin{proof}[Proof of Theorem~\ref{thm:main}]
Take the sequence $(\mu_m)_{m=0}^\infty$ defined in Section~\ref{sec:feldman} with parameters as in Section~\ref{subsec:parameters}. Fix $m\ge1$. Proposition~\ref{pro:coupling-convergence} gives $\fcpl(\mu_m,\mu_0)\le\frac2{L(m)}$.
 
For each $k\ge\max\{m,k_0(m)\}$, Proposition~\ref{pro:two-time-integral} gives
\[
\inf_{\lambda\in\Jng(\mu_0,\mu_m)}\int\fw_{L(k)}\,d\lambda\;\ge\;\frac38\Bigl(1-\frac{12}{r(k)^2}\Bigr).
\]
As $k\to\infty$ we have $L(k)\to\infty$ and $r(k)\to\infty$, so the lengths $\ell=L(k)$ form a subsequence along which the quantity $\inf_\lambda\int\fw_\ell\,d\lambda$ is bounded below by numbers tending to $\frac38$. Hence
\[
\fjoin(\mu_m,\mu_0)\;=\;\limsup_{\ell\to\infty}\ \inf_{\lambda\in\Jng(\mu_0,\mu_m)}\int\fw_\ell\,d\lambda\;\ge\;\frac38 . \qedhere
\]
\end{proof}
 
\begin{rem}\label{rem:why-couplings-escape}
The coupling constructed in Proposition~\ref{pro:coupling-convergence}
is nevertheless highly nonstationary.  The completed permutation
$\widehat i_q$ agrees with the natural time change on all but the spacer
fraction, so most paired orbit points are close in the edit distance,
while the remaining positions are paired arbitrarily in order to keep
both marginals exact.

What fails is invariance under $\sigma\times\sigma$: the natural time
change has an increasing lag, and hence cannot be followed by a joining.
This is precisely what Proposition~\ref{pro:two-time-integral} detects.
\end{rem}

\begin{rem}\label{rem:variants}
The definition of $\fjoin$ used the $\limsup$ in $\ell$, matching the definition of $\fcpl$. For joinings, however, all the natural variants coincide: by Kingman's subadditive ergodic theorem, for every joining $\lambda$ the limit $\lim_\ell\int\fw_\ell\,d\lambda$ exists and equals $\inf_\ell\int\fw_\ell\,d\lambda$, and consequently, the quantity $\inf_{\lambda}\int\fw_\ell\,d\lambda$ converges as $\ell\to\infty$. See Section \ref{sec:joinings} for more details. Therefore, the bound of Theorem~\ref{thm:main}, obtained along the subsequence $\ell=L(k)$, holds for the limit -- i.e., for every joining-based variant of the definition. The non-equivalence is thus not an artefact of the choice of $\limsup$.
\end{rem}

\section{Coupling variants of the \texorpdfstring{$\fbar$}{f-bar}-distance}\label{sec:couplings}

The six
coupling variants of the $\fbar$-distance between Borel probability measures $\mu$ and $\nu$ on $\FS$ are
\begin{align*}
   \fcpl^1(\mu,\nu)&=\liminf_{n\to\infty}\ \inf_{\xi\in\Coup(\mu,\nu)}\int\fw_n\,d\xi,&
   \fcpl^2(\mu,\nu)&=\limsup_{n\to\infty}\ \inf_{\xi\in\Coup(\mu,\nu)}\int\fw_n\,d\xi,\\
   \fcpl^3(\mu,\nu)&=\inf_{\xi\in\Coup(\mu,\nu)}\int\liminf_{n\to\infty}\fw_n\,d\xi,&
   \fcpl^4(\mu,\nu)&=\inf_{\xi\in\Coup(\mu,\nu)}\liminf_{n\to\infty}\int\fw_n\,d\xi,\\
   \fcpl^5(\mu,\nu)&=\inf_{\xi\in\Coup(\mu,\nu)}\limsup_{n\to\infty}\int\fw_n\,d\xi,&
   \fcpl^6(\mu,\nu)&=\inf_{\xi\in\Coup(\mu,\nu)}\int\limsup_{n\to\infty}\fw_n\,d\xi.
\end{align*}
They differ in the order of operations of taking the infimum over couplings, the limit in $n$, and the integral. In the rest of this text, we work with $\fcpl=\fcpl^2$. Since
\[ \inf_{\xi\in\Coup(\mu,\nu)}\int\fw_n\,d\xi\le\int\fw_n\,d\xi_0\] for every
$\xi_0\in\Coup(\mu,\nu)$, taking $\liminf_n$ or $\limsup_n$ and then the
infimum over $\xi\in\Coup(\mu,\nu)$ immediately gives that $\fcpl^1\le\fcpl^4$ and $\fcpl^2\le\fcpl^5$.
Together with $\liminf\le\limsup$ and Fatou's lemma, applied to $\fw_n$ and
to $1-\fw_n$, this yields the following inequalities 
\begin{align}\label{eq:coupling-chains}
   \fcpl^1\le \fcpl^2\le \fcpl^5, \qquad
   \fcpl^3\le \fcpl^4 \le \fcpl^5 \le \fcpl^6, \qquad
   \fcpl^1\le \fcpl^4,
\end{align}
These inequalities are summarised in the diagram (an arrow means $\le$):
\begin{center}
\begin{tikzpicture}[>=stealth, semithick,
    ineq/.style={->, shorten <=2pt, shorten >=2pt},
    every node/.style={inner sep=2pt}]
  \node (altf1) at (0,1.4)   {$\fcpl^1$};
  \node (altf2) at (2.6,1.4) {$\fcpl^2$};
  \node (altf3) at (0,0)     {$\fcpl^3$};
  \node (altf4) at (2.6,0)   {$\fcpl^4$};
  \node (altf5) at (5.2,0)   {$\fcpl^5$};
  \node (altf6) at (7.4,0)   {$\fcpl^6$};
  \draw[ineq] (altf1) -- (altf2);
  \draw[ineq] (altf1) -- (altf4);
  \draw[ineq] (altf3) -- node[above,pos=.35] {Fatou} (altf4);
  \draw[ineq] (altf2) -- (altf5);
  \draw[ineq] (altf4) -- (altf5);
  \draw[ineq] (altf5) -- node[above] {Fatou} (altf6);
\end{tikzpicture}
\end{center}
The reverse estimates require invariance.

\begin{thm}\label{thm:main_couplings_thm}
Let $\mu$ and $\nu$ be $\sigma$-invariant Borel probability measures on
$\FS$. Then
\[
\fcpl^6(\mu,\nu)\le 3\fcpl^1(\mu,\nu)
\qquad\text{and}\qquad
\fcpl^6(\mu,\nu)\le 3\fcpl^3(\mu,\nu).
\]
Consequently, $\fcpl^i(\mu,\nu)\le 3\fcpl^j(\mu,\nu)$ for all
$i,j\in\{1,\dots,6\}$.
\end{thm}

The last assertion follows from the first two because $\fcpl^i\le\fcpl^6$ for
every $i$, and $\fcpl^j\ge\fcpl^1$ for $j\ne3$.

For a
coupling $\xi$ and a scale $n$ we push $\xi$ forward along the $n$
positions of the first coordinate and the positions of the second
coordinate assigned to them by a maximal match of the $n$-prefixes, and
record the match in two marker coordinates. The resulting measure on the
enlarged space $Z$ gives mass $1-\int\fw_n\,d\xi$ to the set $C$ of matched
positions. Weak$^*$ limits of such measures along scales $n$ tending to
infinity have marginals $\mu$ and $\nu$, and on $C$ they are invariant
under the map $S$ taking a matched position to the next matched position, whose displacements
$R_1,R_2$ (number of positions skipped in one step) in the two coordinates are integrable
(Theorem~\ref{thm:existence}; invariance of $\mu,\nu$ enters only here,
through the ergodic theorem for $\sigma$). For any such measure, the
ergodic theorem for $S$ and Jensen's inequality give
$\int\limsup_n\fw_n\le3\,\widehat\xi(Z\setminus C)$
(Theorem~\ref{thm:estimate}).

\begin{rem}\label{rem:invariance-needed}
Theorem~\ref{thm:main_couplings_thm} fails without invariance. Let $x=0^\infty$ and
$y=1^{\ell_1}0^{\ell_2}1^{\ell_3}0^{\ell_4}\cdots$ with
$\ell_{j+1}\ge j(\ell_1+\dots+\ell_j)$ for all $j$. The range of a match of
$x_{[0,n)}=0^n$ and $y_{[0,n)}$ is a set of positions of zeros in $y_{[0,n)}$, and
every such set is the range of a match, so
$\fw_n(x,y)=1-\#\{0\le i<n:y_i=0\}/n$; this is at most $1/(2j)$ for
$n=\ell_1+\dots+\ell_{2j}$ and at least $1-1/(2j)$ for
$n=\ell_1+\dots+\ell_{2j+1}$. The only coupling of $\delta_x$ and
$\delta_y$ is $\delta_{(x,y)}$, so $\fcpl^1(\delta_x,\delta_y)=0$ and
$\fcpl^6(\delta_x,\delta_y)=1$.
\end{rem}

\begin{rem}
We do not know whether any two of the six variants can differ for invariant
measures; in particular, neither $\fcpl^1\le\fcpl^3$ nor
$\fcpl^3\le\fcpl^1$ is known. The constant $3$ is the one the proof gives;
we do not know whether it can be improved.
\end{rem}

Our route follows Ornstein, Rudolph, and
Weiss~\cite[\S2]{Ornstein82equivalence}. Their Definition~2.4
defines the distance between ergodic processes using the limit
inferior of finite-block distances. In the paragraph following
\cite[Proposition~2.7]{Ornstein82equivalence}, they state that ``infinitely many $n$'' may be
replaced by ``all $n$ sufficiently large''. At the finite level,
\cite[Definition~2.3]{Ornstein82equivalence} requires the word distance to be at most
$\varepsilon$ outside a set of coupling measure at most
$\varepsilon$. Immediately after that definition, they also allow
the infimum of the mean word distance over couplings. These two
finite-block conventions are uniformly equivalent, by Markov's
inequality and the bound $0\leq\bar f\leq1$ for word distances.
Thus, their discussion gives the uniform equivalence of
$\bar f^1$ and $\bar f^2$ on ergodic measures.

We build a coupling between two invariant marked extensions of $\mu$ and $\nu$. The marked state space and the associated shift are
\[
W=\FS\times\binFS,\qquad T(u,e)=(\sigma u,\sigma e).
\]
By an invariant marked extension of $\mu$ we mean a $T$-invariant probability measure on $W$ whose marginal on $\FS$ equals $\mu$. The binary component indicates which sites take part in a match. We will define the two extensions together with their coupling in one construction. The coupling is not required to be invariant under $T\times T$; instead, when restricted to configurations with matched origins, it will be invariant for the product of the corresponding induced transformations.

The construction has two stages. First, fix $n\geq 1$. For each pair of words $w,v\in\alf^n$ choose a maximal match  $\pi_n(w,v)$. The maximal scale-$n$ match between $(x,y)\in A^{\mathbb N}\times A^{\mathbb N}$  is the maximal match between $x_{[0,n)}$ and $y_{[0,n)}$. It is denoted as $\pi_n(x,y)$. We add to $(x,y)$ two additional \emph{marker rows} $a^{(n)}(x,y),b^{(n)}(x,y)\in\{0,1\}^{\mathbb N}$, which are just the characteristic functions of the domain and range of their maximal match; that is, for $i,j\in\N$ we have\[ a^{(n)}(x,y)_i=1 \quad\Longleftrightarrow\quad i\in\Dom(\pi_n(x,y)), \] and \[ b^{(n)}(x,y)_j=1 \quad\Longleftrightarrow\quad j\in\Rng(\pi_n(x,y)). \] As $x$ and $y$ vary through $\FS\times\FS$, we obtain a collection of scale-$n$ marked configurations $(x,y,a^{(n)}(x,y),b^{(n)}(x,y))$. Since $\pi_n(x,y)$ is order preserving, the match is uniquely determined by its domain and range. We perform this construction separately at each scale $n$; marker rows belonging to different values of $n$ are never combined. We complete $\pi_n(x,y)$ to a permutation $\widehat{\pi}_n(x,y)$ of $[0,n)$ by pairing the complements of $\Dom(\pi_n(x,y))$ and $\Rng(\pi_n(x,y))$ in an order preserving way. 
The completion also pairs the unmatched positions, but the marker rows distinguish these artificial pairs from the pairs belonging to $\pi_n(x,y)$. The scale-$n$ marked configurations are naturally elements of the \emph{marked space}, that consists of quadruples
$Z=\FS\times\FS\times\binFS\times\binFS$, whose elements $z=(x,y,a,b)\in Z$ we call \emph{marked pairs}. We interpret $a_i=1$ as ``the position $i$ of $x$ is marked'' and $b_j=1$ as ``the position $j$ of $y$ is marked''. We consider the product (non-diagonal) action $\tau$ of $\N^2$, induced on $Z$ by $\gamma^{1,3}=\sigma\times\operatorname{id}\times\sigma\times\operatorname{id}$ and $\gamma^{2,4}=\operatorname{id}\times\sigma\times\operatorname{id}\times\sigma$ that is, for $(i,j)\in\Nat^2$ and $z=(x,y,a,b)\in Z$ we set
\[
\tau^{(i,j)}(x,y,a,b)=(\sigma^i(x),\sigma^j(y),\sigma^i(a),\sigma^j(b)).
\]
Grouping the coordinates as $((x,a),(y,b))$ identifies $Z$ with $W\times W$. We retain the order $(x,y,a,b)$ in our formulas.

We define the clopen set
\[
C=\{(x,y,a,b)\in Z : a_0=b_0=1,\ x_0=y_0\}.
\]
For a sequence $e\in\binFS$, we let $R(e)$ be the usual next visit time of $e$ to the cylinder $[1]$ under the shift action, that is, $R(e)=\min\{r\ge1: e_r=1\}$, with
$R(e)=\infty$ if there is no such $r$.  We put $R_1(x,y,a,b)=R(a)$,
$R_2(x,y,a,b)=R(b)$. Thus, if $z=(x,y,a,b)\in Z$, then $R_1(z)$ is the least $r\ge1$ with
$\tau^{(r,0)}(z)\in\{z\in Z: a_0=1\}$, and $R_2(z)$ is the least $r\ge1$ with
$\tau^{(0,r)}(z)\in\{z\in Z: b_0=1\}$. We call the functions $R_1$ and $R_2$ the return functions. The return functions are Borel because for $\ell=1,2$ and for each $K>0$ the set
$\{z\in Z: R_\ell(z)\le K\}$ is clopen.
Recall that, for each pair of words $w,v\in A^n$, we first fixed a maximal match $\pi_n(w,v)$, and then set $\pi_n(x,y)=\pi_n(x_{[0,n)},y_{[0,n)})$. The marker rows, defined as the indicator functions of the domain and range of the match, therefore depend only on these prefixes. Consequently, the map
\[
(x,y)\mapsto(x,y,a^{(n)}(x,y),b^{(n)}(x,y))
\]
is continuous. For $0\le i<n$, we define
\begin{equation}\label{def:zni}
\begin{split}
    z^{n,i}(x,y) &= \tau^{(i,\widehat{\pi}_n(x,y)(i))} \bigl(x,y,a^{(n)}(x,y),b^{(n)}(x,y)\bigr)\\&=\bigl(
        \sigma^i (x),\,
        \sigma^{\widehat{\pi}_n(x,y)(i)}(y),\,
        \sigma^i (a^{(n)}(x,y)),\,
        \sigma^{\widehat{\pi}_n(x,y)(i)}(b^{(n)}(x,y))
    \bigr).\end{split} \end{equation} 
The point $z^{n,i}(x,y)$ is the scale-$n$ marked configuration $(x,y,a^{(n)}(x,y),b^{(n)}(x,y))$ of $(x,y)$ shifted to the position $i$ in $(x,a)$ coordinates, and in $(y,b)$ coordinates, shifted to the position $\widehat{\pi}_n(x,y)(i)$ assigned to  $i$ by the completed match.
Note that
\begin{equation}\label{eq:in-C}
z^{n,i}(x,y)\in C\quad\Longleftrightarrow\quad i\in\Dom(\pi_n(x,y)).
\end{equation}

Given a coupling $\xi\in\mathcal C(\mu,\nu)$, we can now average it along the match $\widehat{\pi}_n$ by setting \[ \widehat{\xi}_n = \frac{1}{n}\sum_{i=0}^{n-1} \bigl(z^{n,i}\bigr)_*\xi. \] 
Thus, for every Borel set $B$ in the marked space $Z$, we have
\[
\widehat{\xi}_n(B)
=\int_{\FS\times\FS}\frac1n\sum_{i=0}^{n-1}
\one_B\bigl(z^{n,i}(x,y)\bigr)\,d\xi(x,y).
\]
The measure $\widehat{\xi}_n$ records the frequencies of marked configurations seen from the positions of the finite matches. In particular, 
\[ \widehat{\xi}_n(C) = \int \frac{|\Dom(\pi_n(x,y))|}{n} \,d\xi(x,y) = 1-\int\bar f_n\,d\xi. \] 
 For fixed $n$, completing the match $\pi_n$ to a permutation
$\widehat\pi_n$ ensures that the first two coordinate marginals
of $\widehat\xi_n$ are $\mu$ and $\nu$, provided that $\mu$ and
$\nu$ are shift-invariant.

We use $n$ for a fixed block length and $N$ for a Borel measurable scale function $N\colon \FS\times\FS\to\{1,2,\ldots\}$. For every Borel set $B\subseteq Z$, we define
\begin{equation}\label{eq:marked-measure}
  \widehat\xi_N(B)
  :=
  \int_{\FS\times\FS}
  \frac1{N(x,y)}
  \sum_{i=0}^{N(x,y)-1}
  \one_B\bigl(z^{N(x,y),i}(x,y)\bigr)
  \,d\xi(x,y).
\end{equation}
Equivalently,
\[
  \widehat\xi_N
  =
  \sum_{\ell=1}^{\infty}
  \frac1\ell\sum_{i=0}^{\ell-1}
  (z^{\ell,i})_*
   \bigl(\xi|_{\{N=\ell\}}\bigr),
\]
where $\{N=\ell\}$ is an abbreviation for the Borel set
\[
\{(x,y)\in\FS\times\FS:N(x,y)=\ell\}.
\]
We obtain a Borel probability measure $\widehat\xi_N$ on $Z$, which we call the \emph{match-averaged $\xi$ at scale $N$}. When we apply this construction to a coupling $\xi_k$ at scale $N_k$, we abbreviate the resulting measure as $\widehat\xi_k$. If $N(x,y)\equiv n$, the construction agrees with the fixed-scale measure $\widehat\xi_n$ defined above.
It follows from the definition of $\widehat\xi_N$ that for every bounded Borel function $g\colon Z\to\Real$, we have
\begin{equation}\label{eq:marked-integral}
\int_{Z} g\,d\widehat\xi_N
=\int\frac1{N(x,y)}\sum_{i=0}^{N(x,y)-1}
 g\bigl(z^{N(x,y),i}(x,y)\bigr)\,d\xi(x,y),
\end{equation}
The projection of $\widehat\xi_N$ onto the first two coordinates need not be a coupling of $\mu$ and $\nu$ when $N$ depends on $(x,y)$.
Nevertheless, given a sequence $(N_k)_{k=1}^\infty$ of Borel measurable scales and a sequence $(\xi_k)_{k=1}^\infty$ of couplings of $\mu$ and $\nu$ satisfying \[ \inf_{x,y}N_k(x,y)\longrightarrow\infty\quad\text{as }k\to\infty \]
we can form a sequence $(\widehat{\xi}_k)_{k=1}^\infty$, where $\widehat{\xi}_k$ is the match-averaged $\xi_k$ at the scale $N_k$. Every weak$^*$ accumulation point $\widehat\xi$ is a coupling of two invariant marked extensions
\[
\eta_1=(\operatorname{pr}_{13})_*\widehat\xi,\qquad
\eta_2=(\operatorname{pr}_{24})_*\widehat\xi
\]
of $\mu$ and $\nu$, respectively. Indeed, averaging over all positions makes both marked marginals approximately $T$-invariant, with only endpoint errors; exact invariance holds in the limit. Together with the matching invariance described below, this makes $\widehat\xi$ a \emph{marked coupling}, as in Definition~\ref{def:marked}. Its projection onto $(x,y)$ belongs to $\Coup(\mu,\nu)$.

The second stage uses the induced maps of these invariant extensions. On the set
\[
D=\{(u,e)\in\FS\times\binFS:e_0=1\},
\]
the first-return map of $T$ is
\[
T_D(u,e)=T^{R(e)}(u,e)=(\sigma^{R(e)}u,\sigma^{R(e)}e),
\]
defined wherever $R(e)<\infty$. For $z=(x,y,a,b)\in Z$ such that $R_1(z)<\infty$ and $R_2(z)<\infty$, we define
\[
S(z)=\tau^{(R_1(z),R_2(z))}(z).
\]
Under the above grouping of coordinates, the restriction of $S$ to $D\times D$ is exactly $T_D\times T_D$ on its domain. The same formula defines $S$ even when the initial marker at one or both origins is zero; there it advances each coordinate to its next marked position. Note that $C\subset D\times D$ imposes the additional condition $x_0=y_0$. Thus, $S$ need not map an arbitrary point of $C$ back into $C$; this property holds almost everywhere for a marked coupling, as shown below. Note that $S$ is continuous on each clopen set $\{(x,y,a,b)\in Z: R_1(z)=r_1,\ R_2(z)=r_2\}$; hence, it is Borel
on its domain. 

Thus, $S$ moves simultaneously to the next marked position in each coordinate. For a finite match, the successive marked points form a finite $S$-orbit segment. That is,  if $(x,y)\in \FS\times\FS$, $n\ge 1$, $\Dom(\pi_n(x,y))=\{i_1<\dots<i_m\}$, and
$\Rng(\pi_n(x,y))=\{j_1<\dots<j_m\}$ are such that $\pi_n(x,y)(i_t)=j_t$, then
setting $w_t:=z^{n,i_t}(x,y)$ for $t=1,\ldots,m$, we have
\begin{equation}\label{eq:S-step}
R_1(w_t)=i_{t+1}-i_t,\qquad R_2(w_t)=j_{t+1}-j_t,\qquad S(w_t)=w_{t+1}
\qquad\text{for }1\le t<m.
\end{equation}

The normalisation of $\widehat{\xi}$ to $C$ is $S$-invariant. Furthermore, $R_1$ and $R_2$ become $\widehat{\xi}$-integrable observables over the infinite orbits of $S$. More precisely, when $c=\widehat{\xi}(C)>0$, the probability measure \[ \rho=\frac{\widehat{\xi}|_C}{c} \] is $S$-invariant and is supported on the set 
\[
C^+=\bigcap_{t\ge0}S^{-t}[C],
\]
the set of $z\in C$ whose full forward $S$-orbit is defined and contained in
$C$.
For $B\subset Z$ we write
$S^{-1}(B)=\{z\in Z: R_1(z),R_2(z)<\infty,\ S(z)\in B\}$ and
$S^{-t-1}(B)=S^{-1}(S^{-t}(B))$; these sets are Borel when $B$ is. 
Furthermore, if $z\in C^+$ then $S^t(S(z))=S^{t+1}(z)\in C$ for all $t\ge 0$, so $S(C^+)\subseteq C^+$. 
The limiting marker rows in the support of $\widehat{\xi}$ need not arise from one globally selected infinite match. Nevertheless, for $\rho$-almost every point, their successive ones determine an infinite sequence of matched positions.
For $\ell=1,2$, $z\in C^+$, and $m\ge0$, we put
\[
H_\ell(m,z)=\begin{cases}
    0,&\text{when }m=0.\\
    \sum_{t=0}^{m-1}R_\ell(S^t(z)),&\text{for }m\ge 1.
\end{cases}
\]
By induction, $S^m(z)=\tau^{(H_1(m,z),H_2(m,z))}(z)$. Hence, $S^m(z)\in C$ means that
$x_{H_1(m,z)}=y_{H_2(m,z)}$ and $a_{H_1(m,z)}=b_{H_2(m,z)}=1$ for every $m$, thus the pairs \[ \bigl(H_1(m,z),H_2(m,z)\bigr),\qquad m\geq0, \] form an order-preserving match between the first two coordinates of $z\in C^+$. Applying the ergodic theorem to $R_1$ and $R_2$ gives the asymptotic densities of these matched positions in the two coordinates. The bounds on integrals of the two return times then convert the measure of $C$ into a lower bound for the density of the resulting match. Finally, we project $\widehat{\xi}$ onto the first two coordinates: \[ \xi^*=(\operatorname{pr}_{12})_*\widehat{\xi}. \] This projection is a coupling of $\mu$ and $\nu$. It need not be a joining: after forgetting the marker rows, we also forget the $S$-invariant return structure. The match statistics obtained from the $S$-system nevertheless remain valid for $\xi^*$ and give the required bound on \[ \int\limsup_{m\to\infty}\bar f_m\,d\xi^*. \]
In the language of induced systems, $S$ is the product of the two coordinate first-return maps to $D$, and $R_1,R_2$ are their respective return-time functions. The normalised restriction $\rho$ to $C$ is an invariant measure for this product, carried by $C^+$. Ornstein, Rudolph, and Weiss proceed from the matching process to the associated Kakutani skyscrapers, or suspension flow. Here we work directly with the product of the induced maps and apply the ergodic theorem to $S$. The two coordinate return-time functions describe the heights of the corresponding towers. Kac's inequality for the invariant marked marginals $\eta_1,\eta_2$ supplies the integrability needed for the main estimate; see Lemma~\ref{lem:S-inv}. Thus, the present construction uses two invariant marked extensions, coupled through their induced maps, without constructing the suspension.

\subsection{Marked couplings}\label{sec:marked}

Recall that $Z=\FS\times\FS\times\binFS\times\binFS$ consists of marked pairs
$z=(x,y,a,b)$, and
\[
C=\{z\in Z:a_0=b_0=1,\ x_0=y_0\}.
\]
On each marked coordinate, it holds $T(u,e)=(\sigma u,\sigma e)$.
Writing $R(e)=\min\{r\ge1:e_r=1\}$, with
$\min\varnothing=\infty$, we have
\[
S(x,y,a,b)=
(\sigma^{R(a)}x,\sigma^{R(b)}y,
 \sigma^{R(a)}a,\sigma^{R(b)}b)
\]
whenever both return times are finite. Thus, $S$ advances
each coordinate to its next marked position.

\begin{defi}\label{def:marked}
Let $\mu,\nu$ be shift-invariant Borel probability measures on $\FS$. A \emph{marked
coupling} of $\mu$ and $\nu$ is a Borel probability measure $\widehat\xi$
on $Z$ such that
\begin{enumerate}
\item \label{mrk-coup-1} the projection of $\widehat\xi$ to the first two
coordinates in $Z$, denoted by $\xi^*:=(\operatorname{pr}_{12})_*\widehat\xi$, is a coupling of $\mu$ and $\nu$;
\item \label{mrk-coup-2} the marked marginals $\eta_1:=(\operatorname{pr}_{13})_*\widehat\xi$ and $\eta_2:=(\operatorname{pr}_{24})_*\widehat\xi$ are $T$-invariant;
\item \label{mrk-coup-3} $\widehat\xi(C\cap S^{-1}B)=\widehat\xi(B)$ for every Borel set
$B\subseteq C$.
\end{enumerate}
\end{defi}

Thus, after regrouping coordinates, $\widehat\xi$ is a coupling of invariant marked extensions of $\mu$ and $\nu$. We do not require this coupling to be $T\times T$-invariant. Condition~\eqref{mrk-coup-3} instead expresses invariance of its restriction to matched origins under the product $T_D\times T_D$.

\begin{lem}\label{lem:S-inv}
Let $\widehat\xi$ satisfy conditions~\eqref{mrk-coup-1} and~\eqref{mrk-coup-2} of Definition~\ref{def:marked}. Then
\begin{equation}\label{eq:marked-roofs}
\int_C R_\ell\,d\widehat\xi\le1\qquad(\ell=1,2).
\end{equation}
If, in addition, $\widehat\xi$ is a marked coupling with $\widehat\xi(C)>0$, then
$\rho:=\widehat\xi|_C/\widehat\xi(C)$ is an $S$-invariant probability
measure carried by $C^+$, and $R_\ell\in L^1(\rho)$ with
$\int R_\ell\ d\rho\le1/\widehat\xi(C)$ for $\ell=1,2$.   
\end{lem}
\begin{proof}
The marked marginals $\eta_1,\eta_2$ are $T$-invariant. Kac's inequality for the first return to $D$ gives
\[
\int_D R(e)\,d\eta_\ell(u,e)\le1\qquad(\ell=1,2).
\]
Since $C\subseteq(\operatorname{pr}_{13})^{-1}D$ and $C\subseteq(\operatorname{pr}_{24})^{-1}D$, these inequalities imply~\eqref{eq:marked-roofs}. This argument does not use condition~\eqref{mrk-coup-3}.

Now assume that $\widehat\xi$ is a marked coupling with $\widehat\xi(C)>0$.
Taking $B=C$ in condition \eqref{mrk-coup-3} of Definition \ref{def:marked}, we get $\widehat\xi(C\setminus S^{-1}(C))=0$, so $S$ is
defined and maps back into $C$ at $\widehat\xi$-almost every point of $C$.
By induction, applying \eqref{mrk-coup-3} again, this time to $B=C\cap S^{-t}(C)$ and using
$C\cap S^{-1}(C\cap S^{-t}(C))\subseteq C\cap S^{-t-1}(C)$, 
gives $\widehat\xi(C\setminus S^{-t}(C))=0$ for all $t$. Thus
$\widehat\xi(C\setminus C^+)=0$. For every Borel set $B\subseteq C$, applying \eqref{mrk-coup-3} one more time, we have
\[
  \rho(S^{-1}(B))
  =
  \frac{\widehat\xi(C\cap S^{-1}(B))}{\widehat\xi(C)}
  =
  \frac{\widehat\xi(B)}{\widehat\xi(C)}
  =
  \rho(B).
\]
Thus $\rho$ is $S$-invariant. By~\eqref{eq:marked-roofs} and the definition of $\rho$, we have $\int R_\ell\,d\rho\le1/\widehat\xi(C)$ for $\ell=1,2$.
\end{proof}

\begin{thm}\label{thm:estimate}
Let $\widehat\xi$ be a marked coupling of $\mu$ and $\nu$, and let $\xi^*:=(\operatorname{pr}_{12})_*\widehat\xi$ be its projection to the first two coordinates. Then
\begin{equation}\label{ineq:estimate}
\int\limsup_{n\to\infty}\fw_n\,d\xi^*\le 3\,\widehat\xi(Z\setminus C).    
\end{equation}
\end{thm}
Before proving Theorem \ref{thm:estimate}, we state a simple lemma that we will need during the proof.
\begin{lem}\label{lem:counting}
Let $0=p_0$ and $p_1<p_2<\cdots$ be positive integers with $p_t/t\to\alpha\in[1,\infty)$ as $t\to\infty$.
If $Q(n)=\left|\{t\ge0: p_t<n\}\right|$ for $n=1,2,\ldots$, then $Q(n)/n\to1/\alpha$ as $n\to\infty$.
\end{lem}

\begin{proof}
Fix $n\ge 1$ large enough for $Q(n)\ge2$ and  $1\le p_{Q(n)-1}<n\le p_{Q(n)}$.
Thus,
\[
\frac{Q(n)}{p_{Q(n)}}\le\frac{Q(n)}{n}
<\frac{Q(n)}{Q(n)-1}\cdot\frac{Q(n)-1}{p_{Q(n)-1}}.
\]
Since $Q(n)\to\infty$ as $n\to\infty$,
we see that both bounds for $Q(n)/n$ tend to $1/\alpha$ as $n\to\infty$.
\end{proof}

\begin{proof}[Proof of Theorem~\ref{thm:estimate}]
The integrand in \eqref{ineq:estimate} is nonnegative and bounded above by $1$, so we may
assume $c:=\widehat\xi(C)>0$. Let $\rho=\widehat\xi|_C/c$. By Lemma \ref{lem:S-inv} it is an
$S$-invariant Borel probability measure supported on $C^+$ with
$\int R_\ell \ d\rho\le1/c$ for $\ell=1,2$.

Fix $z=(x,y,a,b)\in C^+$. For $\ell=1,2$, the sequences $m\mapsto H_\ell(m,z)$ are strictly increasing. 
Furthermore, $x_{H_1(m,z)}=y_{H_2(m,z)}$ for every
$m\in\N$. For $n\ge1$ and $\ell=1,2$, let $M_\ell(n,z)=\left|\{t\ge0: H_\ell(t,z)<n\}\right|$. The pairs
$(H_1(t,z),H_2(t,z))$ with both entries in $[0,n)$ define a match of $x_{[0,n)}$ and
$y_{[0,n)}$. Furthermore, $t$ is such that both entries of $(H_1(t,z),H_2(t,z))$ are in $[0,n)$ if and only if $0\le t<\min\{M_1(n,z),M_2(n,z)\}$.
Hence,
\begin{equation}\label{eq:fw-bound}
\fw_n(x,y)\le1-\frac{\min\{M_1(n,z),M_2(n,z)\}}{n}.
\end{equation}
Since $S\colon C^+\to C^+$ preserves $\rho$ and the observable $R_\ell$ is in $L^1(\rho)$ for $\ell=1,2$, we conclude from the ergodic theorem that for $\rho$-a.e. $z\in C^+$ there is $E_\ell(z)\in [1,\infty)$ with
\[
\frac1m\sum_{t=0}^{m-1}R_\ell(S^t(z))=
\frac{H_\ell(m,z)}{m}\longrightarrow
E_\ell(z)\text{ as }m\to\infty.
\]
Furthermore, \begin{equation}\label{from-ergodic}\int E_\ell \ d\rho=\int R_\ell \ d\rho\le 1/c\quad\text{for $\ell=1,2$}.\end{equation} 
By
Lemma~\ref{lem:counting}, for $\ell=1,2$ we have $M_\ell(n,z)/n\to1/E_\ell(z)$ as $n\to\infty$. Therefore \eqref{eq:fw-bound} gives
\begin{equation}\label{bound-sum}
\limsup_{n\to\infty}\fw_n(x,y)
\le\max_{\ell=1,2}\Bigl(1-\frac1{E_\ell(z)}\Bigr)
\le
\Bigl(1-\frac1{E_1(z)}\Bigr)+
\Bigl(1-\frac1{E_2(z)}\Bigr).
\end{equation}
The function $t\mapsto1-1/t$ is increasing and concave on $[1,\infty)$,
so Jensen's
inequality yields
\begin{equation}\label{from-Jensen}
 \int\left[
    \left(1-\frac1{E_1}\right)
    +
    \left(1-\frac1{E_2}\right)
  \right]d\rho
\le
  \Bigl(1-\frac1{\int E_1\ d\rho}\Bigr)+
\Bigl(1-\frac1{\int E_2\ d\rho}\Bigr).
\end{equation}
Combining \eqref{from-ergodic} with \eqref{bound-sum} and \eqref{from-Jensen}, we obtain
\[
\int\limsup_{n\to\infty}\fw_n\,d\rho
\le\sum_{\ell=1,2}\Bigl(1-\frac1{\int R_\ell\ d\rho}\Bigr)\le2(1-c).
\]
Bounding the integrand by $1$ on $Z\setminus C$, we have
\begin{multline*}
\int \limsup_{n\to\infty}\fw_n\,d\xi^*=
\int_Z\limsup_{n\to\infty}\fw_n\,d\widehat\xi=\\
c\int\limsup_{n\to\infty}\fw_n\,d\rho
+\int_{Z\setminus C}\limsup_{n\to\infty}\fw_n\,d\widehat\xi
\le 2c(1-c)+(1-c)\le3(1-c).\qedhere
\end{multline*}
\end{proof}

\subsection{Construction of marked couplings}

From now on $\mu$ and $\nu$ are $\sigma$-invariant Borel probability measures on $\FS$. For $k\ge 1$, let
$\xi_k\in\Coup(\mu,\nu)$, and let
$N_k\colon\FS\times\FS\to\{1,2,\dots\}$ be a Borel function (referred to as \emph{a scale}) with
\[
m_k:=\inf_{(x,y)\in\FS\times\FS}N_k(x,y)\longrightarrow\infty \quad\text{as }k\to\infty.
\]
When we consider $\fcpl^1$, we use a sequence of constant (independent of $(x,y)$) scales and varying couplings. When we consider $\fcpl^3$, we use a constant sequence of couplings with scales $N_k$ that depend measurably on $(x,y)$.

\begin{thm}[existence of marker measures]\label{thm:existence}
Let $\mu,\nu$ be shift-invariant Borel probability measures on $\FS$. Assume we have sequences $(\xi_k)$, $(N_k)$ such that for $k\ge 1$, $\xi_k\in\Coup(\mu,\nu)$, and
$N_k\colon\FS\times\FS\to\{1,2,\dots\}$ is a Borel function (referred to as \emph{a scale}) with
\[
m_k:=\inf_{(x,y)\in\FS\times\FS}N_k(x,y)\longrightarrow\infty \quad\text{as }k\to\infty.
\]
Then every weak$^*$
accumulation point $\widehat\xi$ of $(\widehat\xi_k)_{k\ge1}$ is a marked
coupling of $\mu$ and $\nu$, and
\begin{equation}\label{eq:mass-C}
\widehat\xi(Z\setminus C)\le\limsup_{k\to\infty}\int\fw_{N_k(x,y)}(x,y)\,d\xi_k(x,y).
\end{equation}
In particular, its marked marginals are invariant extensions of $\mu$ and $\nu$.
\end{thm}

Accumulation points of the sequence $(\widehat\xi_k)$ exist because $Z$ is compact. Note that the marker coordinates of the support of an
accumulation point need not be the markers of any finite match.

\begin{proof}[Proof of Theorem~\ref{thm:existence}]
Fix $(k_j)$ with $\widehat\xi_{k_j}\to\widehat\xi$ weak$^*$.

\emph{Step 1: $\xi^*:=(\operatorname{pr}_{12})_*\widehat\xi\in\Coup(\mu,\nu)$.} Let $g\colon\FS\to\Real$ be a continuous function. For $n\ge 1$, set
$A_ng(x)=\frac1n\sum_{i=0}^{n-1}g(\sigma^ix)$ to be its Birkhoff average. Let
$g^*\in L^1(\mu)$ be provided by the 
ergodic theorem, so that 
$A_ng\to g^*$ as $n\to\infty$ holds pointwise $\mu$-almost everywhere. Hence, 
$q_r(x):=\sup_{n\ge r}|A_ng(x)-g^*(x)|$ decreases to $0$ as $r\to\infty$ pointwise $\mu$-almost
everywhere. It follows that  $\int q_r\,d\mu\to0$ as $r\to\infty$ by the dominated convergence theorem
(using $q_r\le2\|g\|_\infty$). We extend $g$ to $g_1\colon Z\to \Real$ by setting  $g_1(z)=g(x)$, where $z=(x,y,a,b)\in Z$. Now, 
\eqref{eq:marked-integral} gives
$\int g_1\,d\widehat\xi_k=\int A_{N_k(x,y)}g(x)\,d\xi_k(x,y)$. Since
$N_k\ge m_k$, the first marginal of
$\xi_k$ is $\mu$, and $\int g^*\,d\mu=\int g\,d\mu$, we have that
\[
\Bigl|\int g_1\,d\widehat\xi_k-\int g\,d\mu\Bigr|
\le\int q_{m_k}\,d\mu\longrightarrow0 \quad\text{as }k\to\infty.
\]
Therefore continuity of $g_1$ implies $\int g_1\,d\widehat\xi=\int g\,d\mu$. It follows that the
first marginal of $\widehat\xi$ is $\mu$. To get its second marginal, we define $g_2\colon Z\to \Real$ by   $g_2(z)=g(y)$, where $z=(x,y,a,b)\in Z$. Since
$\widehat\pi_n(x,y)$ is a permutation of $[0,n)$, we have
\[
\frac1n\sum_{i=0}^{n-1}g_2\bigl(z^{n,i}(x,y)\bigr)
=\frac1n\sum_{i=0}^{n-1}g\bigl(\sigma^{\widehat\pi_n(x,y)(i)}y\bigr)
=A_ng(y),
\]
and the same argument as for the first marginal with $\nu$ replacing $\mu$ shows that the second marginal of
$\widehat\xi$ is $\nu$.

\emph{Step 2: the marked marginals are $T$-invariant extensions.}
Let $f\colon W\to\Real$ be continuous. For fixed $(x,y)$ and $n$, write
$a=a^{(n)}(x,y)$ and $b=b^{(n)}(x,y)$. By the definition of $z^{n,i}$,
\[
\frac1n\sum_{i=0}^{n-1}
\bigl(f\circ T-f\bigr)\bigl(\operatorname{pr}_{13}z^{n,i}(x,y)\bigr)
=\frac{f(T^n(x,a))-f(x,a)}n.
\]
For the second marked coordinate, the permutation $\widehat\pi_n(x,y)$ merely reorders the same orbit average, so
\[
\frac1n\sum_{i=0}^{n-1}
\bigl(f\circ T-f\bigr)\bigl(\operatorname{pr}_{24}z^{n,i}(x,y)\bigr)
=\frac{f(T^n(y,b))-f(y,b)}n.
\]
Set $\eta_{1,k}=(\operatorname{pr}_{13})_*\widehat\xi_k$ and
$\eta_{2,k}=(\operatorname{pr}_{24})_*\widehat\xi_k$. Integrating these identities at the scale $n=N_k(x,y)$ and using~\eqref{eq:marked-integral} gives
\[
\left|\int(f\circ T-f)\,d\eta_{\ell,k}\right|
\le\frac{2\|f\|_\infty}{m_k}\longrightarrow0
\qquad(\ell=1,2).
\]
Passing to the subsequence $k_j$ proves condition~\eqref{mrk-coup-2}. Together with Step~1, this says that $\eta_1$ and $\eta_2$ are invariant marked extensions of $\mu$ and $\nu$. The Kac argument in Lemma~\ref{lem:S-inv}, which uses only conditions~\eqref{mrk-coup-1} and~\eqref{mrk-coup-2}, now gives~\eqref{eq:marked-roofs}.

\emph{Step 3: proof of \eqref{eq:mass-C}.} By \eqref{eq:in-C} and
\eqref{eq:marked-integral}, we have
\[
\widehat\xi_k(C)
=\int\frac{|\Dom(\pi_{N_k(x,y)}(x,y))|}{N_k(x,y)}\,d\xi_k(x,y)
=\int\bigl(1-\fw_{N_k(x,y)}(x,y)\bigr)\,d\xi_k(x,y).
\]
Since $C$ is clopen, we also have $\widehat\xi(C)=\lim_j\widehat\xi_{k_j}(C)$, which gives
\eqref{eq:mass-C}.

\emph{Step 4: proof of the condition \eqref{mrk-coup-3} of
Definition~\ref{def:marked}.} For $K\ge1$ let
\[E_K=\{z\in C: R_1(z)\le K,\ R_2(z)\le K\}.\] It is a clopen set on which $S$ is
continuous, so that $E_K\cap S^{-1}(B)$ is clopen for any clopen $B\subseteq C$.
Let $w_t$ and $m$ be as in \eqref{eq:S-step}. If $m=0$, both finite-chain inequalities below are immediate.
Hence, assume that $m\ge1$.
Then $w_m\notin E_K$, and by
\eqref{eq:in-C} only the $w_t$ contribute to sums over $z^{n,i}(x,y)$,
$i<n$, of indicators of subsets of $C$. Since $S(w_t)=w_{t+1}$ for $t<m$,
\[
\sum_{t\le m}1_{E_K\cap S^{-1}B}(w_t)
=\sum_{t<m}1_{E_K}(w_t)1_B(w_{t+1})
\le\sum_{t\le m}1_B(w_t)
\]
and, as $w_t\in C$ for all $t$,
\[
\sum_{t\le m}1_B(w_t)-\sum_{t<m}1_{E_K}(w_t)1_B(w_{t+1})
=1_B(w_1)+\sum_{1<t\le m}1_B(w_t)1_{C\setminus E_K}(w_{t-1})
\le1+\sum_{t\le m}1_{C\setminus E_K}(w_t).
\]
Divide these inequalities by $n=N_k(x,y)$ and integrate against $\xi_k$. By~\eqref{eq:marked-integral} and $N_k\ge m_k$, this gives
\[
\widehat\xi_k(E_K\cap S^{-1}B)\le\widehat\xi_k(B)
\le\widehat\xi_k(E_K\cap S^{-1}B)+\widehat\xi_k(C\setminus E_K)+\frac1{m_k}.
\]
All sets appearing here are clopen. Passing to the subsequence $k_j$ and using $m_{k_j}\to\infty$, we obtain
\[
\widehat\xi(E_K\cap S^{-1}B)\le\widehat\xi(B)
\le\widehat\xi(E_K\cap S^{-1}B)+\widehat\xi(C\setminus E_K).
\]
As $K\to\infty$, $E_K\cap S^{-1}B$ increases to $C\cap S^{-1}B$, and
$C\setminus E_K$ decreases to the set of points of $C$ with an infinite
roof, which is $\widehat\xi$-null by~\eqref{eq:marked-roofs}. Hence
$\widehat\xi(C\cap S^{-1}B)=\widehat\xi(B)$ for clopen $B\subset C$; both
sides are finite measures on $C$, and the clopen subsets of $C$ form an
algebra generating the Borel sets of $C$, so the identity holds for all
Borel $B\subset C$.
\end{proof}

\begin{rem}
The connection with the tower construction of Ornstein, Rudolph,
and Weiss~\cite{Ornstein82equivalence} is that our matched-pair
system $(C^+,\widehat\xi|_{C^+},S)$ serves as the common base
of two towers, with roof functions $R_1$ and $R_2$, respectively.
The tower levels restore the coordinate positions
between successive matched letters. Our proof constructs this
base by compactness and applies the ergodic theorem directly
to the roof functions, without constructing the towers or
passing to a suspension flow. The argument applies directly
to non-ergodic $\mu,\nu$, without passing through the ergodic
decomposition.
\end{rem}

\subsection{Proof of Theorem~\ref{thm:main_couplings_thm}}

Proof of $\fcpl^6\le3\fcpl^1$. Choose a sequence $m_1<m_2<\cdots$ such that
$\inf_{\xi\in\Coup(\mu,\nu)}\int\fw_{m_k}\,d\xi\to\fcpl^1(\mu,\nu)$ as $k\to\infty$. For each $k\ge 1$, pick 
$\xi_k\in\Coup(\mu,\nu)$ with
\[\int\fw_{m_k}\,d\xi_k\le\inf_{\xi\in\Coup(\mu,\nu)}\int\fw_{m_k}\,d\xi+1/k.\]
Apply the construction from Theorem \ref{thm:existence} with the constant scales $N_k(x,y)\equiv m_k$ for every $k\ge 1$ and let
$\widehat\xi$ be a weak$^*$ accumulation point of the sequence $(\widehat\xi_k)_{k=1}^\infty$. By
Theorems~\ref{thm:existence} and~\ref{thm:estimate}, we have
$\xi^*=(\operatorname{pr}_{12})_*\widehat\xi\in\Coup(\mu,\nu)$ and
\[
\fcpl^6(\mu,\nu)\le\int\limsup_{n\to\infty}\fw_n\,d\xi^*
\le3\,\widehat\xi(Z\setminus C)
\le3\lim_{k\to\infty}\int\fw_{m_k}\,d\xi_k
=3\fcpl^1(\mu,\nu).
\]

Proof of $\fcpl^6\le3\fcpl^3$. Fix $\eps>0$. For $x,y\in \FS$, set $\beta(x,y)=\liminf_n\fw_n(x,y)$. Let 
$\xi\in\Coup(\mu,\nu)$ be such that $\int\beta\,d\xi<\fcpl^3(\mu,\nu)+\eps$. For $k\ge1$ and $x,y\in \FS$, let $N_k(x,y)$ be the least $n>k$ with
$|\fw_n(x,y)-\beta(x,y)|<1/k$. Such an $n$ exists. Furthermore, $N_k$ is a Borel function, as
\begin{multline*}
    \{(x,y)\in \FS\times\FS : N_k(x,y)=n\}=\\\{(x,y)\in \FS\times\FS: |\fw_n(x,y)-\beta(x,y)|<1/k\text{ and }|\fw_{n'}(x,y)-\beta(x,y)|\ge1/k\text{ for }k<n'<n\}
\end{multline*}
with $\fw_{n'}$ continuous and $\beta$ Borel; and $\inf N_k\ge k+1$. Apply
the construction from Theorem \ref{thm:existence} with $\xi_k\equiv\xi$ and the scales $N_k$  defined above. Let
$\widehat\xi$ be a weak$^*$ accumulation point of the sequence $(\widehat\xi_k)_{k=1}^\infty$. Since
$|\fw_{N_k(x,y)}(x,y)-\beta(x,y)|<1/k$ for all $(x,y)$, applying Theorems~\ref{thm:existence} and~\ref{thm:estimate}, we obtain
\[
\fcpl^6(\mu,\nu)\le3\,\widehat\xi(Z\setminus C)
\le3\limsup_{k\to\infty}\int\fw_{N_k(x,y)}(x,y)\,d\xi(x,y)
=3\int\beta\,d\xi
<3\bigl(\fcpl^3(\mu,\nu)+\eps\bigr).
\]
Letting $\eps\to0$ finishes the proof. 

\subsection{Metric properties of the six variants of $\fcpl$}
\begin{pro}[Metric properties of the six variants of \texorpdfstring{$\fcpl$}{fcpl}]\label{pro:metric-properties}
Let $\mu_1,\mu_2,\mu_3$ denote shift-invariant Borel probability measures on $\FS$.
\begin{enumerate}
\item[\textup{(a)}] Each of $\fcpl^1,\dots,\fcpl^6$ is symmetric, takes values in $[0,1]$, and satisfies $\fcpl^i(\mu_1,\mu_2)=0$ if and only if $\mu_1=\mu_2$.
\item[\textup{(b)}] $\fcpl^2$, $\fcpl^5$, and $\fcpl^6$ satisfy the triangle inequality; consequently, they are metrics on the set of shift-invariant measures.
\item[\textup{(c)}] $\fcpl^1$, $\fcpl^4$, and $\fcpl^3$ satisfy the mixed triangle inequalities
\begin{align}
\fcpl^1(\mu_1,\mu_3)\;&\le\;\fcpl^1(\mu_1,\mu_2)+\fcpl^2(\mu_2,\mu_3),&\fcpl^1(\mu_1,\mu_3)\;&\le\;\fcpl^2(\mu_1,\mu_2)+\fcpl^1(\mu_2,\mu_3),\label{eq:mixed1}\\
\fcpl^4(\mu_1,\mu_3)\;&\le\;\fcpl^4(\mu_1,\mu_2)+\fcpl^5(\mu_2,\mu_3),&\fcpl^4(\mu_1,\mu_3)\;&\le\;\fcpl^5(\mu_1,\mu_2)+\fcpl^4(\mu_2,\mu_3),\label{eq:mixed4}\\
\fcpl^3(\mu_1,\mu_3)\;&\le\;\fcpl^3(\mu_1,\mu_2)+\fcpl^6(\mu_2,\mu_3),&\fcpl^3(\mu_1,\mu_3)\;&\le\;\fcpl^6(\mu_1,\mu_2)+\fcpl^3(\mu_2,\mu_3),\label{eq:mixed3}
\end{align}
Combined with Theorem~\ref{thm:main_couplings_thm}, this yields the quasi-triangle inequalities: for $i=1,3,4$ we have 
\begin{equation}\label{eq:quasi-triangle}
\fcpl^i(\mu_1,\mu_3)\;\le\;\fcpl^i(\mu_1,\mu_2)+3\,\fcpl^i(\mu_2,\mu_3),
\qquad
\fcpl^i(\mu_1,\mu_3)\;\le\;3\fcpl^i(\mu_1,\mu_2)+\fcpl^i(\mu_2,\mu_3).
\end{equation}
Moreover, for $i=1,3,4$ and all $\mu,\nu$  we have $\tfrac13\,\fcpl^5(\mu,\nu)\le\fcpl^i(\mu,\nu)\le\fcpl^5(\mu,\nu)$. 
\end{enumerate}
\end{pro}
\begin{proof}
\emph{(a)} All six versions are symmetric. Furthermore, they all vanish at the diagonal, that is, $\fcpl^i(\mu,\mu)=0$ for every $\mu$ and $i=1,\ldots,6$.
 
Using shift-invariance\footnote{
Shift-invariance of $\mu$ and $\nu$ is used in the cylinder-frequency
estimate below and in the applications of Theorem~\ref{thm:main_couplings_thm}.
} of $\mu$ and $\nu$ and Proposition~\ref{pro:frequency-bound}, for every word $w$, we have
\[
\abs{\mu([w])-\nu([w])}\;\le\;2\,\abs{w}\cdot\fcpl^1(\mu,\nu).
\]
Hence, $\fcpl^1$ separates shift invariant measures. Theorem \ref{thm:main_couplings_thm} ensures that all the other versions separate them too.
 
 \emph{(b).} It follows from the standard glueing lemma and subadditivity of $\limsup$. 

\emph{(c).}~~It follows from the standard glueing lemma and a standard inequality $\liminf_n(a_n+b_n)\le\liminf_n a_n+\limsup_n b_n$. 
\end{proof}

\begin{cor}
All six versions induce the same topology and the same uniform structure on the set of shift-invariant measures. 
\end{cor}

\begin{rem}[Invariance is necessary]\label{rem:invariance-necessary}
On the set of \emph{all} Borel probability measures, the six variants of $\fbar$ fail to separate points, so the restriction to shift-invariant measures in Proposition~\ref{pro:metric-properties} is necessary. Let $x\in\FS$ satisfy $\sigma x\ne x$ and put $\mu=\delta_x$, $\nu=\delta_{\sigma (x)}$. The only coupling of $\mu$ and $\nu$ is $\delta_{(x,\sigma (x))}$. Matching the letters $x_1,\dots,x_{n-1}$, which appear in both windows $x_{[0,n)}$ and $x_{[1,n+1)}$, gives $\fw_n(x,\sigma (x))\le\frac1n$. Hence $\fbar(x,\sigma (x))=0$ and all six versions vanish at $(\mu,\nu)$, although $\mu\ne\nu$.
\end{rem}
 
\begin{rem}[On the exact triangle inequality for $\fcpl^1$, $\fcpl^3$, $\fcpl^4$]
\label{rem:exact-triangle}
We do not know whether any of the three  versions of $\fbar$ using limit inferior (that is, $\fcpl^1$, $\fcpl^3$, $\fcpl^4$) satisfies the triangle inequality. The obstruction is that the sequences $n_k$ and $n'_k$ along which the two limit inferiors are attained need not coincide. Any counterexample for $\fcpl^1$ would require a pair of invariant measures with $\fcpl^1<\fcpl^2$, i.e., a pair for which the sequence $a_n=\inf_{\xi}\int\fw_n\,d\xi$ does not converge; we do not know whether this can happen. Note that removing the last letter from each prefix shows $\abs{a_{n+1}-a_n}\le\frac2n$, so $(a_n)_{n\ge1}$ is slowly varying and its set of limit points is the whole interval $[\fcpl^1,\fcpl^2]$. By contrast, no such issue arises when couplings are replaced by joinings, where all six versions are \emph{equal} (Theorem~\ref{thm:joining-equality}). 
\end{rem}

\subsection{Generic points from small distance}\label{subsec:generic}
 
We conclude this section by describing the relation between the distances on measures and the $\fbar$ pseudo-distance between corresponding generic points. In the proof of Proposition~\ref{pro:coupling-convergence}, the $\fbar$-closeness of the generic points $z$ and $z^{(m)}$ is used to obtain $\fbar$-closeness of the invariant measures they generate. A related principle already appears in Ornstein--Rudolph--Weiss (cf.\ \cite[Proposition~2.5, pp.~8--9]{Ornstein82equivalence}): for generic points $x$ and $y$ generating ergodic measures, the coupling distance can be controlled by the asymptotic edit distance between $x$ and $y$, and the same argument works with a limit inferior.

For non-ergodic measures, one can obtain analogous statements by passing to ergodic components, choosing couplings measurably, and assembling them afterwards. We prefer to avoid this additional machinery. Instead, we use directly the marked-coupling construction from Section~\ref{sec:couplings}.

There, the approximating marked measures are obtained by pushing forward a coupling $\xi\in\Coup(\mu,\nu)$ along finite matches. This guarantees that, at every finite stage, the first two coordinates are built from measures whose marginals are exactly $\mu$ and $\nu$. For a fixed pair of generic points $x$ and $y$, however, the natural starting measure is the Dirac mass at $(x,y)$. After averaging along the completed finite match, its first two marginals are only the empirical orbit measures of $x$ and $y$. These are not equal to $\mu$ and $\nu$ at finite scales, but they converge weakly$^*$ to them by genericity.

Thus, the generic-point argument is not literally covered by the construction of Section~\ref{sec:couplings}. Nevertheless, in this special case the convergence of the marginals is immediate, while the remaining finite-chain estimates are unchanged. Rather than enlarging the general construction to allow approximating marginals, we record the corresponding argument separately below.

\begin{cor}[Generic points]\label{cor:generic-points}
Let $x,y\in\FS$ be generic for shift-invariant measures
$\mu$ and $\nu$, respectively. Then, for every $j=1,\ldots,6$,
\[
\fcpl^j(\mu,\nu)
\le
3\liminf_{n\to\infty}\fw_n(x,y).
\]
\end{cor}

\begin{proof}
Put
\[
\beta:=\liminf_{n\to\infty}\fw_n(x,y).
\]
Choose $n_k\to\infty$ such that
\[
\fw_{n_k}(x,y)\longrightarrow\beta.
\]
Using maximal matches of the prefixes
$x_{[0,n_k)}$ and $y_{[0,n_k)}$, completed to permutations, construct
the marked empirical measures as above. Their first two marginals are
the empirical orbit measures
\[
\frac1{n_k}\sum_{i=0}^{n_k-1}\delta_{\sigma^i (x)}
\quad\text{and}\quad
\frac1{n_k}\sum_{i=0}^{n_k-1}\delta_{\sigma^i (y)},
\]
and hence converge weakly$^*$ to $\mu$ and $\nu$, respectively. In the proof of Theorem~\ref{thm:existence} we had marginals $\mu$ and $\nu$, respectively. Nevertheless, we still follow the same steps as in the proof of Theorem~\ref{thm:existence}. Steps~2--4 of that proof do not depend on marginals and apply without change. In Step~1, the genericity of $x$ and $y$ replaces the invariance of marginals: the two empirical
marginals converge weakly$^*$ to $\mu$ and $\nu$. Thus, every
accumulation point is a marked coupling $\widehat\xi$ of  $\mu$ and $\nu$ satisfying
\[
\widehat\xi(C)=1-\beta.
\]
By Theorem~\ref{thm:estimate}, we have
\[
\fcpl^6(\mu,\nu)\le3\beta.
\]
Since every one of the six variants is bounded above by $\fcpl^6$,
the result follows.
\end{proof}

Let us complete the picture by citing the result going in the other direction. 
\begin{pro}[cf.\ {\cite[Proposition~2.5]{Ornstein82equivalence}}]\label{pro:generic-from-f1}
For ergodic measures $\mu$ and $\nu$ and every $\eps\in(0,1)$ there exist generic points
$x$ for $\mu$ and $y$ for $\nu$ such that
\[
\liminf_{n\to\infty}\fw_n(x,y)\;\le\;\fcpl^1(\mu,\nu)+\eps.
\]
\end{pro}

We get an analogous result for $f^3$.

\begin{lem}\label{lem:generic-from-f3}
For ergodic measures $\mu$ and $\nu$ and every $\eps>0$ there exist generic points $x$ for
ergodic $\mu$ and $y$ for $\nu$ such that 
\[
\liminf_{n\to\infty}\fw_n(x,y)\;\le\;\fcpl^3(\mu,\nu)+\eps.
\]

\end{lem}
 
\begin{proof}
Choose a coupling $\xi$ of $\mu$ and $\nu$ with
$\int\liminf_n\fw_n\,d\xi<\fcpl^3(\mu,\nu)+\eps$. Since $\mu$ and $\nu$ are ergodic, the
set $G_\mu$ of generic points of $\mu$ has full $\mu$-measure, and likewise for $G_\nu$;
as the marginals of $\xi$ are $\mu$ and $\nu$, the Cartesian product $G_\mu\times G_\nu$
has full $\xi$-measure. There is a point in this full-measure set at which the function is no larger than its integral. Thus, there is a pair $(x,y)\in G_\mu\times G_\nu$ with
$\liminf_n\fw_n(x,y)\le\int\liminf_n\fw_n\,d\xi<\fcpl^3(\mu,\nu)+\eps$.
\end{proof}

\section{Equality of the joining versions}\label{sec:joinings}
 
We complete the picture by showing that all versions of the $\fbar$ distance
defined through optimal transport over \emph{joinings} (shift-invariant
couplings) agree. Let us emphasise that by ``agree'' we mean not merely equivalent,
but \emph{equal} for every pair of invariant measures, regardless of whether they are ergodic or not. 
Recall that for $\sigma$-invariant probability
measures $\mu,\nu$ on $\FS$, we write  $\Jng(\mu,\nu)$ for the nonempty set of their joinings ($\Jng(\mu,\nu)\neq\emptyset$ because it contains
$\mu\times\nu$). We set
\begin{align*}
   \fjoin^1(\mu,\nu)&=\liminf_{n\to\infty}\ \inf_{\lambda\in\Jng(\mu,\nu)}\int\fw_n\,d\lambda,&
   \fjoin^2(\mu,\nu)&=\limsup_{n\to\infty}\ \inf_{\lambda\in\Jng(\mu,\nu)}\int\fw_n\,d\lambda,\\
   \fjoin^3(\mu,\nu)&=\inf_{\lambda\in\Jng(\mu,\nu)}\int\liminf_{n\to\infty}\fw_n\,d\lambda,&
   \fjoin^4(\mu,\nu)&=\inf_{\lambda\in\Jng(\mu,\nu)}\liminf_{n\to\infty}\int\fw_n\,d\lambda,\\
   \fjoin^5(\mu,\nu)&=\inf_{\lambda\in\Jng(\mu,\nu)}\limsup_{n\to\infty}\int\fw_n\,d\lambda,&
   \fjoin^6(\mu,\nu)&=\inf_{\lambda\in\Jng(\mu,\nu)}\int\limsup_{n\to\infty}\fw_n\,d\lambda.
\end{align*}
For any $\mu$ and $\nu$, these definitions yield the same
inequalities as in \eqref{eq:coupling-chains}, namely
\[
\fjoin^1\le \fjoin^2\le \fjoin^5, \qquad \fjoin^3\le \fjoin^4 \le \fjoin^5\le \fjoin^6,
\qquad \fjoin^1\le \fjoin^4 .
\]
 
The main difference from the coupling case is that the $\sigma\times\sigma$-invariance of joinings makes Kingman's subadditive ergodic theorem available.
By Lemma~\ref{lem:concat-fw}, for all $x,y\in\FS$ and $n,m\ge1$ we have
\begin{equation}\label{eq:subadd}
(n+m)\,\fw_{n+m}(x,y)\;\le\;n\,\fw_n(x,y)+m\,\fw_m(\sigma^nx,\sigma^ny)
\end{equation}
because concatenating a maximal match of the length-$n$ prefixes with a maximal match of the
following length-$m$ windows yields a match of the length-$(n{+}m)$ prefixes. Thus the formula
$g_n(x,y):=n\,\fw_n(x,y)$ defines a nonnegative subadditive cocycle over
$(\sigma\times\sigma)$, with $0\le g_n\le n$.
 
\begin{thm}\label{thm:joining-equality}
For all $\sigma$-invariant probability measures $\mu,\nu$ on $\FS$, it holds
\[
\fjoin^1(\mu,\nu)=\fjoin^2(\mu,\nu)=\cdots=\fjoin^6(\mu,\nu).
\]
\end{thm}
 
\begin{proof}
Fix a joining $\lambda\in\Jng(\mu,\nu)$. By Kingman's subadditive ergodic theorem \cite{Kingman1968},
applied to the cocycle $(g_n)$ over the measure-preserving system
$(\sigma\times\sigma,\lambda)$, the limit
\[
\fbar(x,y)\;=\;\lim_{n\to\infty}\fw_n(x,y)
\]
exists for $\lambda$-almost every pair $(x,y)$. In particular,
$$\liminf_n\fw_n(x,y)=\limsup_n\fw_n(x,y)=\fbar(x,y)$$ holds for $\lambda$-a.e. $(x,y)$. Since $0\le\fw_n\le1$, the
dominated convergence theorem gives $\int\fw_n\,d\lambda\to\int\fbar\,d\lambda$. Furthermore, the sequence $a_n:=\int g_n\,d\lambda$ is subadditive because integrating \eqref{eq:subadd} and
using the invariance of $\lambda$ gives $a_{n+m}\le a_n+a_m$. By Fekete's lemma, 
\begin{equation}\label{eq:kingman-integrals}
\int\fbar\,d\lambda
=\lim_{n\to\infty}\int\fw_n\,d\lambda
=\inf_{n\ge 1}\int\fw_n\,d\lambda .
\end{equation}
 
Consequently, for each fixed joining $\lambda\in\Jng(\mu,\nu)$ the four quantities
\[
\int\liminf_{n\to\infty}\fw_n\,d\lambda,\quad
\liminf_{n\to\infty}\int\fw_n\,d\lambda,\quad
\limsup_{n\to\infty}\int\fw_n\,d\lambda,\quad
\int\limsup_{n\to\infty}\fw_n\,d\lambda
\]
are all equal $\int\fbar\,d\lambda$; taking infima over $\lambda\in\Jng(\mu,\nu)$, we obtain 
\[
\fjoin^3(\mu,\nu)=\fjoin^4(\mu,\nu)=\fjoin^5(\mu,\nu)=\fjoin^6(\mu,\nu)=\inf_{\lambda\in\Jng(\mu,\nu)}\int\fbar\,d\lambda .
\]
Moreover, substituting the right-hand side of \eqref{eq:kingman-integrals}
for $\int\fbar\,d\lambda$ \eqref{tag-2} in the formula for $\fjoin^6$, and  then exchanging the two infima \eqref{tag-1}, we obtain
\begin{align*}
\fjoin^6(\mu,\nu)=\inf_{\lambda\in\Jng(\mu,\nu)}\int\fbar\,d\lambda 
\labelrel={tag-2}\inf_{\lambda\in\Jng(\mu,\nu)}\,\inf_{n\ge 1}\int\fw_n\,d\lambda
&\labelrel={tag-1}\inf_{n\ge 1}\,\inf_{\lambda\in\Jng(\mu,\nu)}\int\fw_n\,d\lambda\\
&\le\;\liminf_{n\to\infty}\,\inf_{\lambda\in\Jng(\mu,\nu)}\int\fw_n\,d\lambda
=\fjoin^1 (\mu,\nu).
\end{align*}
Since we already know that $\fjoin^1(\mu,\nu)\le\fjoin^2(\mu,\nu)\le\fjoin^5(\mu,\nu)=\fjoin^6(\mu,\nu)$, the proof is finished. 
\end{proof}
 
\begin{cor}\label{cor:joining-limit}
For all $\sigma$-invariant probability measures $\mu,\nu$ on $\FS$, the sequence
$$n\mapsto\inf_{\lambda\in\Jng(\mu,\nu)}\int\fw_n\,d\lambda$$ converges, and
\[
\lim_{n\to\infty}\ \inf_{\lambda\in\Jng(\mu,\nu)}\int\fw_n\,d\lambda
\;=\;\inf_{\lambda\in\Jng(\mu,\nu)}\int\fbar\,d\lambda
\;=\;\fjoin^i(\mu,\nu)\quad\text{for every }i\in\{1,\ldots,6\} .
\]
\end{cor}
 
\begin{proof}
By Theorem~\ref{thm:joining-equality}, we have $\gamma=\fjoin^1(\mu,\nu)=\fjoin^2(\mu,\nu)$, so the $\liminf$ and the $\limsup$ of the sequence $n\mapsto\inf_{\lambda\in\Jng(\mu,\nu)}\int\fw_n\,d\lambda$ coincide. It follows that the sequence converges, and its limit is the
common value $\gamma$, which equals
$\fjoin^i(\mu,\nu)$ for $i\in\{1,\ldots,6\}$.
\end{proof}
 
\begin{rem}
Corollary~\ref{cor:joining-limit} is what makes lower bounds along subsequences of window
lengths conclusive for the joining distance: a bound
\[
\inf_{\lambda\in\Jng(\mu,\nu)}\int\fw_{n_k}\,d\lambda\;\ge\;c
\qquad\text{for infinitely many }n_k
\]
bounds the limit; hence, every version $\fjoin^i$ is bounded below by $c$. 
We do not address whether the infimum over joinings is attained
in general. Corollary~\ref{cor:equality} shows that the product
joining is optimal when one marginal is $\fbar$-concentrated.

\end{rem}

\section{Equality of the coupling and joining versions of the \texorpdfstring{$\fbar$}{f-bar}-distance at loosely Kronecker measures}

We show that all six coupling variants and the joining distance
coincide whenever at least one of the two measures is loosely
Kronecker, i.e.\ ergodic, of zero entropy, and loosely Bernoulli.
The key tool is a transport--spread inequality: for arbitrary
shift-invariant measures $\mu,\nu$, we have
\[
\fjoin(\mu,\nu)
\le\min\{\fcpl^1(\mu,\nu),\fcpl^3(\mu,\nu)\}
  +\min\{\spr(\mu),\spr(\nu)\},
\]

where $\spr(\mu)=\int\fbar\,d(\mu\times\mu)$ is the $\fbar$-cost of the independent
self-joining, and $\spr(\mu)=0$ characterises the loosely Kronecker measures among the
ergodic ones. The main theorem gives ergodic measures at which the two distances
differ, whereas the results below show that they agree whenever one
of the measures is loosely Kronecker. This suggests asking whether
the equality extends to loosely Bernoulli measures of positive
entropy. The spread argument below does not by itself settle that
case; see Question~\ref{que:positive-entropy}.

\subsection{The spread and the transport--spread inequality}\label{sec:spread}
 
\begin{defi}\label{def:spread}
The \emph{spread} $\spr(\mu)$ of a shift-invariant measure $\mu$ on $\FS$ is the mean $\fbar$-distance
between two independent $\mu$-distributed points, that is, 
\[
\spr(\mu)\;:=\;\int\fbar\,d(\mu\times\mu)
\;=\;\lim_{n\to\infty}\spr_n(\mu),
\qquad
\spr_n(\mu):=\int\fw_n\,d(\mu_n\times\mu_n).
\]
The limit exists by Kingman's theorem  applied to the joining $\mu\times\mu$. We
call $\mu$ \emph{$\fbar$-concentrated} if $\spr(\mu)=0$. 
\end{defi}

\begin{rem}\label{rem:self-coupling-cost}
Informally, $\spr(\mu)$ measures how far two independent $\mu$-typical names are from one
another; concentration says that, at every large scale, almost all names look alike in the
edit distance. 
We emphasise that the spread is a
\emph{mean} pairwise distance, not a diameter: it is small when most pairs of names are
$\fbar$-close, and is insensitive to a small set of far-apart pairs. The spread is a self-coupling cost. It is the cost, against $\fbar$, of
transporting $\mu$ to itself independently.  Thus $\spr(\mu)$ measures the price of coupling $\mu$
to itself \emph{without} using the correlations that the diagonal exploits, and it is
exactly this price that the transport--spread inequality charges.
\end{rem}
 
The whole point of this section is the following two-line lemma, a triangle
inequality for the Wasserstein cost built on the metric $\fw$.
 
\begin{lem}[Transport--spread inequality]\label{lem:transport-spread}
Fix $n\ge 1$. Let $\rho,\rho'$ be probability measures on $\alf^n$. Then
\[
\int\fw_n\,d(\rho\times\rho')
\;\le\;\int\fw_n\,d(\rho\times\rho)
\;+\;\inf_{\xi\in\Coup(\rho,\rho')}\int\fw_n\,d\xi .
\]
\end{lem}
 
\begin{proof}
Fix a coupling $\xi\in\Coup(\rho,\rho')$ and glue it to the independent self-coupling
$\rho\times\rho$ along their common marginal $\rho$. It is easy to see that the glued
measure is the product measure $\Pi=\rho\times\xi$. 
Its three two-dimensional marginals are
\[
\Pi_{12}=\rho\times\rho,\qquad
\Pi_{23}=\xi,\qquad
\Pi_{13}=\rho\times\rho',
\]
the last one because integrating out $z_2$ leaves $z_1\sim\rho$ independent of
$z_3\sim\rho'$, where $(z_1,z_2,z_3)\in \alf^n\times\alf^n\times\alf^n$ . 
Integrating the pointwise triangle inequality
$\fw_n(z_1,z_3)\le\fw_n(z_1,z_2)+\fw_n(z_2,z_3)$ against $\Pi$ now gives
\begin{align*}
\int\fw_n\,d(\rho\times\rho')
=\int\fw_n(z_1,z_3)\,d\Pi
&\le\int\fw_n(z_1,z_2)\,d\Pi+\int\fw_n(z_2,z_3)\,d\Pi\\
&=\int\fw_n\,d(\rho\times\rho)+\int\fw_n\,d\xi .
\end{align*}
To finish the proof, we take the infimum over $\xi\in\Coup(\rho,\rho')$.
\end{proof}

 \begin{thm}\label{thm:spread-bound}
For all shift-invariant probability measures $\mu,\nu$ on $\FS$,
we have
\begin{align*}
\fjoin(\mu,\nu)
&\le \int\fbar\,d(\mu\times\nu)\\
&\le \min\{\fcpl^1(\mu,\nu),\fcpl^3(\mu,\nu)\}
     +\min\{\spr(\mu),\spr(\nu)\}.
\end{align*}
\end{thm}
 
\begin{proof}
By the symmetry of $\fw$, we may assume $\spr(\mu)=\min\bigl(\spr(\mu),\,\spr(\nu)\bigr)$. For each $n\ge1$, let
$T_n:=\inf_{\xi\in\Coup(\mu,\nu)}\int\fw_n\,d\xi$; since every coupling of $\mu,\nu$ projects to
a coupling of the prefix laws $\mu_n,\nu_n$ with the same $\fw_n$-cost, an application of
Lemma~\ref{lem:transport-spread} (with $\rho=\mu_n$, $\rho'=\nu_n$) gives
\[
\int\fw_n\,d(\mu\times\nu)\;\le\;\spr_n(\mu)+T_n
\qquad\text{for every }n\ge 1 .
\]
As $n\to\infty$, the left-hand side converges to $\int\fbar\,d(\mu\times\nu)$ (we use here that $\mu\times\nu$ is a joining). Furthermore, the sequence $\spr_n(\mu)$ converges
to $\spr(\mu)$, and $\liminf_{n\to\infty}T_n=\fcpl^1(\mu,\nu)$ by definition. Hence,
\begin{multline}\label{ineq:f1}
\fjoin(\mu,\nu)\le\int\fbar\,d(\mu\times\nu)
=\lim_{n\to\infty}\int\fw_n\,d(\mu\times\nu)\\
\le \spr(\mu)+\liminf_{n\to\infty}T_n
=\fcpl^1(\mu,\nu)+\min\bigl(\spr(\mu),\,\spr(\nu)\bigr).
    \end{multline}
    
    To obtain the bound involving $\fcpl^3$, fix
$\xi\in\Coup(\mu,\nu)$ and put $\Pi:=\mu\times\xi$.
Then $\Pi$ is a measure on $\FS\times\FS\times\FS$, and its marginals on the first two and the first and the last coordinate of $\Pi$ are
$\mu\times\mu$ and $\mu\times\nu$, respectively.
Both measures are $\sigma\times\sigma$ invariant. Hence, Kingman's theorem applied to $\mu\times\mu$ and $\mu\times\nu$ gives that for $\Pi$-almost every $(x_1,x_2,x_3)$ we have
\[
\fw_n(x_1,x_2)\longrightarrow\fbar(x_1,x_2),
\qquad
\fw_n(x_1,x_3)\longrightarrow\fbar(x_1,x_3).
\]
Hence, for $\Pi$-almost every $(x_1,x_2,x_3)$
when we take the limit inferior as $n\to\infty$ in
\[
\fw_n(x_1,x_3)
\le\fw_n(x_1,x_2)+\fw_n(x_2,x_3)
\]
we obtain that
\begin{equation}\label{ineq:to-int}
\fbar(x_1,x_3)
\le\fbar(x_1,x_2)+\liminf_{n\to\infty}\fw_n(x_2,x_3).
    \end{equation}
Integrating \eqref{ineq:to-int} over $\FS\times\FS\times\FS$ with respect to $\Pi$ and using the fact that $\mu\times\mu$ and $\mu\times\nu$ are marginals of $\Pi$, we obtain
\begin{equation}\label{ineq:to-inf}
\int\fbar\,d(\mu\times\nu)
\le\spr(\mu)+\int\liminf_{n\to\infty}\fw_n\,d\xi.    
\end{equation}
Taking the infimum over $\xi\in\Coup(\mu,\nu)$ in \eqref{ineq:to-inf} gives
\begin{equation}\label{ineq:f3}    
\int\fbar\,d(\mu\times\nu)
\le\spr(\mu)+\fcpl^3(\mu,\nu).
\end{equation}
To finish the proof, combine the bounds \eqref{ineq:f1} and \eqref{ineq:f3} with $\spr(\mu)=\min\bigl(\spr(\mu),\,\spr(\nu)\bigr)$.
\end{proof}

\begin{cor}[Equality at concentrated measures]\label{cor:equality}
Suppose at least one of the shift-invariant measures $\mu,\nu$
on $\FS$ is $\fbar$-concentrated. Then, for every
$i\in\{1,\ldots,6\}$,
\begin{equation}
\fcpl^i(\mu,\nu)
=\fjoin(\mu,\nu)
=\int\fbar\,d(\mu\times\nu).
\end{equation}
In particular, the product joining is optimal.
\end{cor}

\begin{proof}
The inequalities~\eqref{eq:coupling-chains} and the inclusion
$\Jng(\mu,\nu)\subseteq\Coup(\mu,\nu)$ give
\[
\min\{\fcpl^1,\fcpl^3\}
\le\fcpl^i\le\fcpl^6\le\fjoin
\le\int\fbar\,d(\mu\times\nu)
\qquad(i=1,\ldots,6).
\]
Since $\min\{\spr(\mu),\spr(\nu)\}=0$,
Theorem~\ref{thm:spread-bound} gives 
$\int\fbar\,d(\mu\times\nu)\le \min\{\fcpl^1(\mu,\nu),\fcpl^3(\mu,\nu)\}$.
\end{proof}

\begin{rem}[Spread bounds the coupling--joining gap]\label{cor:gap}
For all shift-invariant measures $\mu,\nu$ on $\FS$ and every
$i\in\{1,\ldots,6\}$, we have
\[
0\le\fjoin(\mu,\nu)-\fcpl^i(\mu,\nu)
\le\min\{\spr(\mu),\spr(\nu)\}.
\]

In particular, applying this observation to the sequence of measures $(\mu_m)_{m=0}^\infty$ provided by the main theorem 
(recall that for $m\ge 1$ these measures satisfy $\fcpl(\mu_0,\mu_m)\le\frac2{L(m)}$ and  $\fjoin(\mu_0,\mu_m)\ge\frac38$), we get
\[
\spr(\mu_0)\;\ge\;\frac38-\frac2{L(m)}\ \ \text{for every }m\ge1,
\text{ hence}\qquad
\spr(\mu_0)\;\ge\;\frac38.
\]

Similarly,
\[
  \spr(\mu_m)\ge\frac38-\frac2{L(m)}
  \qquad(m\ge1).
\]
Hence, neither $\mu_0$ nor any $\mu_m$ for $m\ge1$ is
$\fbar$-concentrated. Once Proposition~\ref{pro:identification} is
established, it follows that none of these measures is loosely
Kronecker.
\end{rem}
 
\subsection{Concentration, clustering, and loose Bernoullicity}\label{sec:lk}
 
We now identify the ergodic concentrated measures as the loosely Kronecker ones. Write
$B(u,\eps)=\{v\in\alf^n:\fw_n(u,v)\le\eps\}$ for the $\fw_n$-ball around $u\in\alf^n$.
 
\begin{lem}\label{lem:clustering}
For a shift-invariant measure $\mu$ on $\FS$ the following are equivalent:
\begin{enumerate}
\item[\textup{(i)}] $\spr(\mu)=0$;
\item[\textup{(ii)}] for every $\eps>0$ there is $N$ such that for all $n\ge N$ there is
$G_n\subseteq\alf^n$ with $\mu_n(G_n)\ge1-\eps$ and $\fw_n(u,v)\le\eps$ for all
$u,v\in G_n$;
\item[\textup{(iii)}] for every $\eps>0$ there is $N$ such that for all $n\ge N$ there is
$u_n\in\alf^n$ with $\mu_n\bigl(B(u_n,\eps)\bigr)\ge1-\eps$.
\end{enumerate}
\end{lem}
 
\begin{proof} Fix $\eps>0$. 

(i)$\Rightarrow$(iii): Take $N$ such that $\spr_n(\mu)\le\eps^2$ for $n\ge N$ and fix such an $n$. 
Since \[\spr_n(\mu)=\int\int \fw_n(x_n,y_n)\,d\mu_n(y_n)\,d\mu_n(x_n),\] there must be $u_n\in\alf^n$ satisfying $\int\fw_n(u_n,\cdot)\,d\mu_n\le\eps^2$. Then  Markov's
inequality gives $\mu_n(B(u_n,\eps))\ge1-\eps$.

(iii)$\Rightarrow$(ii):
Apply (iii) with $\eps/2$ and set
$G_n:=B(u_n,\eps/2)$. Then
$\mu_n(G_n)\ge1-\eps/2\ge1-\eps$, and by the triangle inequality
\[
  \fw_n(u,v)\le\eps
  \qquad(u,v\in G_n).
\]
 
(ii)$\Rightarrow$(i): Let $N$ be given by (ii). For $n\ge N$, use (ii) again to get $G_n$. Then
$\spr_n(\mu)\le\eps+\mu_n\times\mu_n\bigl((G_n\times G_n)^c\bigr)\le\eps+2\eps$, so
$\spr(\mu)=\lim_{n\to\infty}\spr_n(\mu)\le3\eps$. As $\eps>0$ was arbitrary, (i) follows.
\end{proof}
 
\begin{pro}\label{pro:identification}
An ergodic shift-invariant measure $\mu$ on $\FS$ is
$\fbar$-concentrated if and only if it is loosely
Kronecker ($\mu$ has zero entropy and is loosely Bernoulli).
\end{pro}
 
\begin{proof}
The name-clustering property of
Lemma~\ref{lem:clustering}(ii) is a standard characterisation of \emph{loosely Kronecker} (equivalently, \emph{standard}) measures; see
\cite{feldman1976,Ornstein82equivalence}. 
\end{proof}
 
We can now state the main conclusion in its final form.

\begin{thm}[Coupling equals joining at loosely Kronecker measures]
\label{thm:lk}
Let $\mu$ be loosely Kronecker and let $\nu$ be an arbitrary
shift-invariant measure on $\FS$. Then
\[
\fcpl^i(\mu,\nu)=\fjoin(\mu,\nu)
\qquad\text{for every }i\in\{1,\ldots,6\}.
\]
In particular:
\begin{enumerate}
\item[\textup{(a)}] all coupling and joining variants coincide
on the set of loosely Kronecker measures;
\item[\textup{(b)}] if $(\mu_k)$ is a sequence of shift-invariant
measures and $\fcpl^i(\mu_k,\mu)\to0$ for some
$i\in\{1,\ldots,6\}$, then $\fjoin(\mu_k,\mu)\to0$.
\end{enumerate}
\end{thm}

\begin{proof}
Proposition~\ref{pro:identification} gives $\spr(\mu)=0$,
so Corollary~\ref{cor:equality} applies.
For \textup{(b)}, use that the equality holds for every pair $(\mu_k,\mu)$ since $\mu$ is loosely Kronecker.
\end{proof}

\begin{rem}
It is worth emphasising that only \emph{one} of the two measures needs to
be loosely Kronecker; the other is arbitrary. 
\end{rem}
 
\subsection{Beyond zero entropy}\label{sec:beyond}

The argument above is based on spread, and it does not directly yield equality at
positive-entropy measures because, by 
Proposition~\ref{pro:identification}, such a measure is never
$\fbar$-concentrated.

\begin{que}\label{que:positive-entropy}
Let $\mu$ be an ergodic loosely Bernoulli measure of positive entropy.

\begin{enumerate}
\item[(a)] Is
\[
  \fcpl(\mu,\nu)=\fjoin(\mu,\nu)
\]
for every ergodic measure $\nu$?

\item[(b)]  Does the following weaker statement hold: for every
$\eps>0$ there exists $\delta>0$ such that, for every ergodic
measure $\nu$,
\[
  \fcpl(\mu,\nu)<\delta
  \quad\Longrightarrow\quad
  \fjoin(\mu,\nu)<\eps?
\]
\end{enumerate}
\end{que}

A positive answer to \textup{(a)} implies a positive answer to
\textup{(b)}. We do not know either statement. It is also natural to
ask whether property \textup{(b)} characterises loosely Bernoulli
ergodic measures.

\section{Normalized edit distance}

This short section is devoted to the choice of normalisation for the edit
distance on finite words of possibly different lengths. 

The classical normalisation, e.g., used by Feldman,
\[
\fw_{\mathrm{av}}(u,v)
:=
1-\frac{2\,\operatorname{LCS}(u,v)}{|u|+|v|}
\]
does not satisfy the triangle inequality on words of different lengths.
Indeed, 
\[\fw_{\mathrm{av}}(0,1)=1>\frac23 = \fw_{\mathrm{av}}(0,01)+\fw_{\mathrm{av}}(01,1).
\]

This is the reason why we prefer another normalisation throughout the paper
\[
\fw(u,v)
=
1-\frac{\operatorname{LCS}(u,v)}{\max\{|u|,|v|\}}.
\]

These two normalised versions are close  when the difference between the lengths of words is relatively small and coincide when the lengths are equal. More literally,
\[
0 \le \fw(u,v)-\fw_{\mathrm{av}}(u,v)
\le \frac{\left||u|-|v|\right|}{|u|+|v|}.\]
Our version has one advantage: it is a metric. In particular, $\fw$ satisfies the triangle inequality. Similarly to the classical normalisation, it behaves well under
concatenation, as recorded below.

\begin{pro}
The distance $\fw$ is a metric on $\alf^+$.
\end{pro}

\begin{proof}
Symmetry and separation of points are immediate. We prove the triangle inequality.

Let $u,v,w\in\alf^+$ and put
\[
a=|u|,\qquad b=|v|,\qquad c=|w|.
\]
For words of a fixed common length $N$, the restriction of $\fw$ to
$\alf^N$ is a metric, since
\[
\fw(r,s)
=
1-\frac{\operatorname{LCS}(r,s)}{N}
\]
is the usual insertion--deletion edit distance divided by the constant $2N$.

We reduce the general case to this fixed-length situation by padding
words with new symbols.

First, suppose that $b\le \max\{a,c\}$. Set $N:=\max\{a,c\}$, and let $\#$ be a symbol not contained in $\alf$. Pad each of
$u,v,w$ on the right by copies of $\#$ until it has length $N$, and
denote the resulting words by $\widetilde u,\widetilde v,\widetilde w$. For any two words $r,s\in\{u,v,w\}$, put $M_{r,s}:=\max\{|r|,|s|\}$. Since $\#$ does not occur in $\alf$ and all copies of $\#$ are
appended at the right end, every common subsequence of
$\widetilde r$ and $\widetilde s$ consists of a common subsequence
of $r$ and $s$, followed by at most
\[
  \min\{N-|r|,N-|s|\}=N-M_{r,s}
\]
copies of $\#$. Consequently,
\[
  \operatorname{LCS}(\widetilde r,\widetilde s)
  =
  \operatorname{LCS}(r,s)+N-M_{r,s},
\]
and hence
\[
\fw(\widetilde r,\widetilde s)=
  1-
  \frac{\operatorname{LCS}(r,s)+N-M_{r,s}}{N}
  =
  \frac{M_{r,s}-\operatorname{LCS}(r,s)}{N}=
  \frac{M_{r,s}}{N}\,\fw(r,s).
\]
Since \(M_{u,w}=N\), this gives $\fw(\widetilde u,\widetilde w)=\fw(u,w)$. Moreover, \(M_{u,v}\le N\) and \(M_{v,w}\le N\), so
\[
  \fw(\widetilde u,\widetilde v)\le\fw(u,v),
  \qquad
  \fw(\widetilde v,\widetilde w)\le\fw(v,w).
\]
The three padded words have the same length, so the triangle
inequality on words of fixed length gives
\[
  \fw(u,w)
  =
  \fw(\widetilde u,\widetilde w)
  \le
  \fw(\widetilde u,\widetilde v)
  +
  \fw(\widetilde v,\widetilde w)
  \le
  \fw(u,v)+\fw(v,w).
\]

Now suppose that $b>\max\{a,c\}$. Set $N=b$, and choose two distinct new symbols
$\#_1,\#_2\notin\alf$.
Pad $u$ on the right with copies of $\#_1$ and $w$ with copies of
$\#_2$ until both have length $N$, obtaining
$\widetilde u$ and $\widetilde w$. Since neither new symbol occurs in
$v$,
\[
\fw(\widetilde u,v)=\fw(u,v),
\qquad
\fw(v,\widetilde w)=\fw(v,w).
\]
Moreover,
\[
\operatorname{LCS}(\widetilde u,\widetilde w)
=
\operatorname{LCS}(u,w),
\]
and therefore
\[
\fw(u,w)
=
1-\frac{\operatorname{LCS}(u,w)}{\max\{a,c\}}
\le
1-\frac{\operatorname{LCS}(u,w)}{N}
=
\fw(\widetilde u,\widetilde w).
\]
Thus
\[
\fw(u,w)
\le
\fw(\widetilde u,\widetilde w)
\le
\fw(\widetilde u,v)+\fw(v,\widetilde w)
=
\fw(u,v)+\fw(v,w). \qedhere
\]
\end{proof}

\begin{lem}[Concatenation inequality]\label{lem:concat-fw}
For all nonempty finite words $u,u',v,v'\in\alf^+$,
we have
\[
  \fw(uv,u'v')
  \le
  \fw(u,u')+\fw(v,v').
\]
More precisely, if $A:=\max\{|u|,|u'|\}$, 
  $B:=\max\{|v|,|v'|\}$, and $M:=\max\{|uv|,|u'v'|\}$,
then
\[
  M\,\fw(uv,u'v')
  \le
  A\,\fw(u,u')+B\,\fw(v,v').
\]
\end{lem}

\begin{proof}
Let
\[
p:=\operatorname{LCS}(u,u'),
\qquad
q:=\operatorname{LCS}(v,v').
\]
Concatenating common subsequences gives
\[
\operatorname{LCS}(uv,u'v')\ge p+q.
\]
Hence
\[
M\,\fw(uv,u'v')
\le
M-p-q.
\]
Since
\[
M
=
\max\{|u|+|v|,\ |u'|+|v'|\}
\le A+B,
\]
we obtain
\[
M\,\fw(uv,u'v')
\le
(A-p)+(B-q)
=
A\,\fw(u,u')+B\,\fw(v,v').
\]
As $A,B\le M$, the claimed inequality follows.
\end{proof}

\appendix

\section{Technical lemmas}

For words $w\in\alf^L$ and $u\in\alf^\ell$ with $\ell\ge L$, let
\begin{equation*}
  \occ_w(u):=\#\Set{0\le i\le \ell-L \mid
    u_iu_{i+1}\cdots u_{i+L-1}=w}
\end{equation*}
denote the \emph{number of occurrences} of $w$ in $u$.
 
\begin{lem}[Occurrence transport]\label{lem:occurrence-transport}
If $u,v\in\alf^\ell$ and $w\in\alf^L$ with $L\le\ell$, then
  \begin{equation*}
    \bigl|\occ_w(u)-\occ_w(v)\bigr|
    \ \le\ 2L\,\ell\,\fw(u,v).
  \end{equation*}
\end{lem}
\begin{proof}
  Set $\delta:=\fw(u,v)$ and let $\pi$ be a match of maximal
  cardinality $M=\ell(1-\delta)$, so that both $u$ and $v$ have
  exactly $\ell\delta$ unmatched indices. If $M=0$, then $\delta=1$
  and the bound is trivial. 
  Assume $M\ge1$ and
  write $\Dom(\pi)=\Set{t_1<t_2<\dots<t_M}$.
 
Call an occurrence of $w$ in $u$ at position $i$ \emph{transportable} if \[\Set{i,i+1,\dots,i+L-1}\subseteq \Dom(\pi)\] and $\pi(t+1)=\pi(t)+1$ for every $t\in\Set{i,\dots,i+L-2}$. For a transportable occurrence,
$w$ occurs in $v$ at position $\pi(i)$. Since $\pi$ is injective, distinct
  transportable occurrences yield distinct occurrences in $v$, whence
  $\occ_w(v)\ge
  \#\Set{\text{transportable occurrences}}$.
 
  It remains to bound the number of non-transportable occurrences. An
  occurrence at $i$ fails to be transportable if its window
  $\Set{i,\dots,i+L-1}$ either (a) contains an unmatched index, or
  (b) consists of matched indices but contains a pair of adjacent indices
  $t,t+1\in\Dom(\pi)$ with $\pi(t+1)\ge\pi(t)+2$. For (a): each of
  the $\ell\delta$ unmatched positions of $u$ lies in at most $L$
  windows of length $L$, so (a) prevents at most $L\ell\delta$ occurrences of $w$ in $u$ from being transportable. 
  For (b): since
  \begin{equation*}
    \sum_{s=1}^{M-1}\bigl(\pi(t_{s+1})-\pi(t_s)\bigr)
    =\pi(t_M)-\pi(t_1)\le\ell-1
  \end{equation*}
  and each summand is at least $1$, at most
  $(\ell-1)-(M-1)=\ell\delta$ of the summands are at least $2$; each pair of adjacent indices
  $t,t+1\in\Dom(\pi)$ with $\pi(t+1)\ge\pi(t)+2$ appearing in (b) must be among these. Furthermore, each such pair lies in at most $L-1$
  windows of length $L$, giving us at most $(L-1)\ell\delta$
  occurrences of such pairs. Altogether
  $\operatorname{occ}_w(u)-\operatorname{occ}_w(v)
  \le L\ell\delta+(L-1)\ell\delta\le2L\ell\delta$. Interchanging the roles of $u$ and $v$ we see that the lemma
  follows.
\end{proof}
 
\begin{pro}\label{pro:frequency-bound}
  Let $\mu$ and $\nu$ be shift-invariant Borel probability measures on $\FS$. Then, for
  every word $w\in\alf^*$ we have
  \begin{equation*}
    \bigl|\mu([w])-\nu([w])\bigr|
    \ \le\ 2\,|w|\cdot
    \liminf_{\ell\to\infty}\,\inf_{\xi\in\Coup(\mu,\nu)}
    \int\fw_\ell\,d\xi
    \ \le\ 2\,|w|\cdot\fcpl(\mu,\nu)
    \ \le\ 2\,|w|\cdot\fjoin(\mu,\nu).
  \end{equation*}
\end{pro}
\begin{proof} The conclusion holds when $w$ is the empty word because then $[w]=\FS$; thus, assume otherwise. 
  Write $L:=|w|$ and let $\ell\ge L$. For any coupling  $\xi\in\Coup(\mu,\nu)$
  the shift invariance of the marginals gives
  \begin{equation*}
    \int \occ_w\bigl(x_{\oddo 0\ell}\bigr)\,d\xi(x,y)
    =\sum_{j=0}^{\ell-L}\mu\bigl(\sigma^{-j}[w]\bigr)
    =(\ell-L+1)\,\mu([w]),
  \end{equation*}
  and likewise with $y$ and $\nu$. Hence, by
  Lemma~\ref{lem:occurrence-transport}, we arrive at
  \begin{equation*}
    (\ell-L+1)\bigl|\mu([w])-\nu([w])\bigr|
    \le\int\bigl|\occ_w\bigl(x_{\oddo 0\ell}\bigr)
    -\occ_w\bigl(y_{\oddo 0\ell}\bigr)\bigr|\,d\xi
    \le 2L\,\ell\int\fw_\ell\,d\xi .
  \end{equation*}
  Taking the infimum over $\xi\in\Coup(\mu,\nu)$ and then the limit
  inferior as $\ell\to\infty$, and using
  $\tfrac{\ell}{\ell-L+1}\to1$, we obtain the first inequality. The other inequalities easily follow. 
\end{proof}

For Borel probability measures $\mu$ and $\nu$ on $\FS$ we set
  \begin{equation}\label{eq:rho}
    \varrho(\mu,\nu)
    :=\sum_{L\ge1}\frac{2^{-L}}{2L\,|\alf|^{L}}
    \sum_{w\in\alf^{L}}\bigl|\mu([w])-\nu([w])\bigr|.
  \end{equation}
Then $\varrho$ is a metric compatible with the weak-$*$ topology on the space of shift-invariant
  measures on $\FS$. Furthermore, by summing inequalities obtained in
  Proposition~\ref{pro:frequency-bound} over $w\in\alf^L$ and
  $L\ge1$, we get
  \begin{equation}\label{ineq:rho-fcpl-fjoin}
    \varrho(\mu,\nu)
    \ \le\ \liminf_{\ell\to\infty}\,\inf_{\xi\in\Coup(\mu,\nu)}
    \int\fw_\ell\,d\xi
    \ \le\ \fcpl(\mu,\nu)\ \le\ \fjoin(\mu,\nu).
  \end{equation}
Given $u\in \alf^n$ with $\mu([u])>0$ we define the conditional measure
$\mu(\cdot\mid[u])$ by setting $\mu(A\mid[u])=\mu(A\cap[u])/\mu([u])$ for every Borel set $A\subseteq \FS$.

\begin{lem}\label{lem:coupling-extension}
Let $\mu,\nu$ be Borel probability measures on $\FS$ and $n\ge 1$. If $f\colon \FS\times\FS\to\Real$ is a continuous function such that $f(x,y)$ depends only on $(x_0^{n-1},y_0^{n-1})$, then
\[
\inf_{\gamma\in\Coup(\mu,\nu)}\int f\,d\gamma
=\min_{\theta\in\Coup(\mu_n,\nu_n)}\int f\,d\theta .
\]
\end{lem}

\begin{proof}
Since $f(x,y)$ depends only on $(x_0^{n-1},y_0^{n-1})$, each $\gamma\in\Coup(\mu,\nu)$
projects to some $\theta\in\Coup(\mu_n,\nu_n)$ with the same integral, so ``$\ge$'' holds.
Conversely, for $\theta\in\Coup(\mu_n,\nu_n)$ and
for Borel sets $A,B\subseteq\FS$,
\[
\gamma_\theta(A\times B)
=\sum_{u,v\in\alf^n,\;\theta(u,v)>0}\theta(u,v)\,\mu(A\mid[u])\,\nu(B\mid[v])
\]
and extend it to arbitrary Borel subsets of $\FS\times\FS$ by the Carathéodory construction. We get a Borel probability measure $\gamma_\theta$ on $\FS\times\FS$ whose marginals are $\mu$ and $\nu$, and the map $(x,y)\mapsto(x_0^{n-1},y_0^{n-1})$ projects it to $\theta$, so
$\int f\,d\gamma_\theta=\int f\,d\theta$, giving ``$\le$''.
The minimum is attained since $\Coup(\mu_n,\nu_n)$ is compact and
$\theta\mapsto\int f\,d\theta$ is affine and continuous.
\end{proof}
\begin{lem}[Repair lemma]\label{lem:repair}
Let \(X\) and \(Y\) be compact metric spaces. Let \(\lambda\) be a
coupling of \(\mu \in \mathcal{P}(X)\) and
\(\nu' \in \mathcal{P}(Y)\), and let \(\nu \in \mathcal{P}(Y)\). Set
\[
\delta
    := \sup \bigl\{
        \lvert \nu(A)-\nu'(A) \rvert :
        A \subseteq Y \text{ is Borel}
        \bigr\}.
\]
Then there exists a coupling \(\xi\) of \(\mu\) and \(\nu\) such that
\[
\left|
    \int_{X\times Y} f\,d\xi
    -
    \int_{X\times Y} f\,d\lambda
\right|
\leq \delta
\]
for every Borel function \(f\colon X\times Y\to[0,1]\).
\end{lem}

\begin{proof}
Let
\[
\Delta_Y := \{(y,y):y\in Y\}.
\]
By the maximal coupling theorem, there exists a coupling
\(\kappa\) of \(\nu'\) and \(\nu\) such that
\[
\kappa(\Delta_Y^{\mathrm c})=\delta.
\]

Apply the glueing lemma to \(\lambda\) and \(\kappa\) along their common
marginal \(\nu'\). Thus, there exists a probability measure
\(\eta\) on \(X\times Y\times Y\), with coordinates
\((x,y',y)\), such that
\[
(\pi_{1,2})_*\eta=\lambda
\qquad\text{and}\qquad
(\pi_{2,3})_*\eta=\kappa,
\]
where \(\pi_{i,j}\) denotes the projection onto coordinates \(i\) and
\(j\). Define
\[
\xi := (\pi_{1,3})_*\eta.
\]
The first marginal of \(\xi\) is \(\mu\), and its second marginal is
\(\nu\). Hence, \(\xi\) is a coupling of \(\mu\) and \(\nu\).

For every Borel function \(f\colon X\times Y\to[0,1]\), we have
\begin{multline*}
\left|
    \int f\,d\xi-\int f\,d\lambda
\right|
=
\left|
    \int_{X\times Y\times Y}
        \bigl(f(x,y)-f(x,y')\bigr)
        \,d\eta(x,y',y)
\right|                                                     \\
\leq
\int_{X\times Y\times Y}
    \left|f(x,y)-f(x,y')\right|
    \,d\eta(x,y',y)                                         \leq
\eta\bigl(\{(x,y',y):y'\neq y\}\bigr)                       =
\kappa(\Delta_Y^{\mathrm c})
=
\delta.\qedhere 
\end{multline*}

\end{proof}

\begin{lem}\label{lem:natural-extension}
Let $\widetilde\mu$ and $\widetilde\nu$ be the natural extensions of
the shift-invariant measures $\mu$ and $\nu$ on $\alf^\N$. Then, for
each $i\in\{1,\ldots,6\}$,
\[
  \fcpl^i(\widetilde\mu,\widetilde\nu)
  =
  \fcpl^i(\mu,\nu)
  \qquad\text{and}\qquad
  \fjoin^i(\widetilde\mu,\widetilde\nu)
  =
  \fjoin^i(\mu,\nu).
\]
\end{lem}

For couplings, projection onto the nonnegative coordinates preserves every forward $\fw_n$-cost, while a one-sided coupling lifts by coupling the conditional pasts over the prescribed pair of futures. For joinings, projection gives one direction, and the natural extension of a one-sided joining gives the other. Natural extension also preserves ergodicity. For ergodic marginals, every ergodic component of a joining has the same marginals, so restricting to ergodic joinings does not alter the relevant infimum.

\subsection*{Acknowledgements}
We thank Benjy Weiss and Philipp Kunde for many helpful conversations on the subject of this paper.

The collaboration of D.~Bucki and D.~Kwietniak with M.~Kupsa, including Kupsa's visits to Krak\'ow, has been supported by a grant from the Faculty of Mathematics and Computer Science under the Strategic Programme Excellence Initiative at Jagiellonian University.

D.~Bucki was supported by NCN (National Science Centre, Poland), Grant no.  2022/47/O/ST1/03299.

D.~Kwietniak was supported by NCN (National Science Centre, Poland), Grant no. 2022/47/B/ST1/02866.

\subsection*{Declaration on the use of generative AI} All mathematical results in this paper were obtained by the authors. Our investigation of the properties of the $\bar f$-distance dates back to at least 2016, as documented by a public discussion on MathOverflow involving M. Kupsa and D.~Kwietniak. The main results were presented by M. Kupsa at seminars at Nicolaus Copernicus University in Toruń (3 June 2025) and Jagiellonian University in Kraków (7 November 2025), and subsequently by D. Bucki at the conference New Directions in Thermodynamic Formalism at CIRM, Marseille-Luminy (22–26 June 2026), and at the University of Warwick (15 October 2026).

During the preparation of the manuscript, we used both ChatGPT (OpenAI) and Claude (Anthropic) to assist with revising the exposition, searching the literature, checking mathematical arguments, identifying potential gaps, and exploring alternative approaches to proofs. The mathematical results are the authors’ own intellectual contributions. The authors take full responsibility for the originality and correctness of the mathematical results and proofs, the accuracy and appropriate use of references, and the final content of the manuscript.
\bibliographystyle{amsplain}
\bibliography{biblio}

\end{document}